\documentclass[fleqn,10pt]{olplainarticle}

\usepackage{amssymb}
\usepackage{url}
\usepackage{longtable}
\usepackage{appendix}
\usepackage[english]{babel}
\usepackage[linguistics]{forest}
\newtheorem{theorem}{Theorem}
\newtheorem{corollary}{Corollary}
\newtheorem{definition}{Definition}
\newtheorem{proposition}{Proposition}

\begin{document}

\title{Understanding the logic behind observed processes}

\author[1]{Marcus Weber$^\ast$}
\author[1]{Melih Yilmaz}
\author[1]{Tayfun G\"uller}
\author[1]{Fazil Safarov}
\author[1,2]{Konstantin Fackeldey}
\author[1]{Francesca Felici}
\author[1]{Surahit Chewle}
\affil[1]{Zuse Institute Berlin, Takustr. 7, 14195 Berlin, Germany, weber@zib.de}
\affil[2]{TU Berlin, Straße des 17. Juni 136, 10623 Berlin, Germany}




\begin{abstract}
Understanding complex processes requires more than tracing individual state transitions. It depends on recognizing how system states are coordinated and how qualitative changes emerge from systemic interactions. Many established analytical approaches rely on predefined state descriptions or continuous geometric representations. These choices are not independent of the analyst’s intention because selecting and constructing features already involves deciding which aspects of the process should be distinguished. For this reason, we treat the creation of features as an essential part of the analysis and view it as a step that must be guided by knowledge about the system under study. To capture this idea, we construct a mathematical framework that models how logical rules can be formed from descriptions of the process and how these descriptions determine the subsets used to characterize state transitions. This framework focuses on the organization of state properties and enables a principled description of transitions based on finite observations without presupposing determinism or predefined parametrizations. To illustrate its applicability, we apply it to a biochemical case study involving molecular dynamics simulations of the protein PTP1B. The framework sharpens the identification and interpretation of conformational transitions by expressing state changes through logical relations that highlight structural dependencies within the system. Overall, this set based perspective provides a compact and interpretable way to analyze complex dynamical systems and offers a promising route for extracting qualitative insight from high dimensional biomolecular simulations.
\end{abstract}

\flushbottom
\maketitle

\thispagestyle{empty}

\section{Introduction}
Many scientific disciplines face the challenge of understanding how complex systems evolve when only limited observations are available. Instead of relying on predefined coordinates, statistical assumptions or fully specified models, this article asks a more fundamental question: How can we describe what changes in a system, and why, using only the distinctions that are meaningful for the process itself? Building on ideas from Boole and Koopman, we develop a mathematical framework that represents system states through subsets and uses observed transitions to derive logical rules about how these subsets relate. In this sense, the article emphasizes coordination rather than trajectories, showing that insight does not arise from individual transitions but from the way states are made distinguishable and coordinated. It introduces a set based modeling perspective in which processes are described through subsets and their relations rather than through geometric or metric structures. Observed transitions are expressed as logical rules derived from data, formalized as statements of the form ``X is followed by~Y''. The framework links algebraic logic with operator theoretic ideas from Koopman theory, and it identifies conditions under which the transition function becomes a ring endomorphism, revealing when the algebraic structure is particularly well behaved. A case study on the protein PTP1B illustrates how this approach clarifies conformational transitions in molecular simulations and highlights structural dependencies within the system.

The analysis of dynamical systems requires more than tracking a sequence of observable events; it demands a conceptual framework that clarifies how states relate to one another and how qualitative changes emerge. Even when processes are examined through quantitative or statistical methods, the ultimate goal is often a qualitative understanding of their structure and evolution. Such an understanding presupposes that states --and therefore transitions-- can be meaningfully distinguished according to \cite{Boole1854}. Without clear criteria for differentiation, the logic of progression remains opaque. Introducing appropriate terminology allows us to define subsets of the state space, thereby enabling precise qualitative descriptions of system behavior.

\subsection{``The possible outcomes in these conditions''}\label{sec:remark}

In the easiest case, we aim to capture the logic of observed processes by rules of the form: \emph{If a state with property $X$ occurs, it is followed by a state with property $Y$.} 
For example, in molecular dynamics, a molecule at a certain receptor site with defined interactions 
may trigger a conformational change that initiates a biological process. In this example, the properties $X$ (molecule at a certain receptor site with defined interactions) and $Y$ (a conformational change of the receptor that initiates a biological process) can be described in terms of conditions on the three-dimensional coordinates of the molecule and receptor atoms. $X$ and $Y$ are subsets of  $\mathbb{R}^{3n}$, where $\mathbb{R}^{3n}$ denotes the common vector space of the system’s coordinates of $n$ atoms. This will be our illustrative example in the end. Another example: If a patient with symptom ``acute chest pain'' is admitted, then ``immediate ECG and blood sampling'' follows. Initially, the patient belonged to the subset $X$ of patients with acute chest pain.  In the subsequent step, he/she belonged to the subset $Y$ of patients who received an ECG and blood sampling. In other words, analyzing the logic behind processes is equivalent to seeking for subsets $X$ of states that are followed by a subset $Y$ of states. 

In this section, the aim is to introduce the mathematical concepts required 
to characterize such a set-based process. However, at this point it is not intended to  make any claims about how descriptive properties of subsets are to be found, nor is it necessarily assumed that such descriptions already exist before analyzing the observations.

\begin{figure}[htb]
\centering
\includegraphics[width=0.6\textwidth]{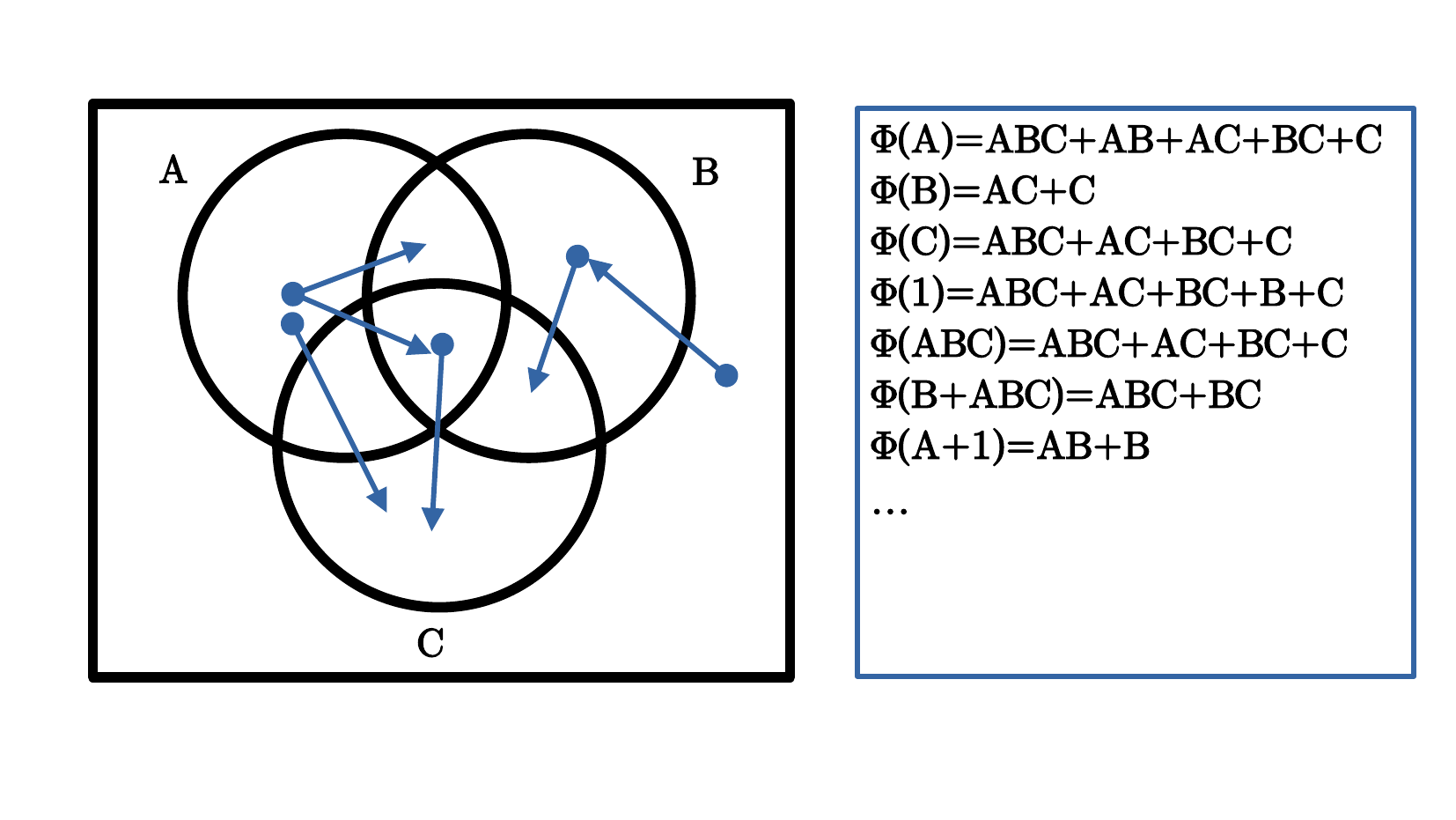}
\caption{\label{fig:Vendogram}{\em Left:} The set $\Omega$ of states in this example is a subset of the two-dimensional plane $\mathbb{R}^2$ (black box). We have observed $6$ transitions (blue arrows) from/to 9 states. Non-deterministic transitions are indicated by a starting point which has multiple end points. With 9 states we can form $2^9=512$ different subsets, all of which could have a different description. In this example we have only used three features $A,B,$ and $C$. With these three features, we can form $8$ different areas in $\Omega$ (formed by intersections of the black circles and by ``outside the circles''). These $8$ areas can be combined to $2^8=256$ subsets of $\Omega$ which can be characterized by $256$ different Boolean polynomial expressions using the Boolean variables $A,B,$ and $C$.  {\em Right:} The transition function $\Phi$ takes as input a characterization of a subset $\Gamma\subseteq S$ of the set $S$ of states in terms of a Boolean polynomial expression. $\Phi$ provides as output a Boolean polynomial expression that characterizes a set $\Gamma'$. This set includes all succeeding states of the process which have starting points in $\Gamma$.}
\end{figure}

The processes considered here are also not necessarily deterministic.  Therefore, the section heading refers to ``possible'' outcomes. We will consider finite observations (\cite{Hopcroft2006, KemenySnell1976, Puterman1994}).  For example, a patient admitted at hospital with chest pain may possibly receive an ECG, but completely different actions could also occur, particularly if the patient shows  an obvious chest injury. The essential point is that the system always transitions from one subset of states to another subset of possible succeeding states. An important aspect of this article is that we aim to infer the process logic from the observation of transitions of that system. Only finitely many transitions are assumed to have been observed, and therefore only finitely many system states. The descriptive terms that we use for the system states are intended to serve the purpose of characterizing and delimiting subsets of the set of all system states. If we have observed $n$ system states, then $2^n$ subsets of system states are constructable, which is a finite number. Thus, we only need a finite number of features to characterize these subsets even in case of continuous state spaces like $\mathbb{R}^d$. Let us denote them as $A,B,C,\ldots$. This situation is shown in Fig.~\ref{fig:Vendogram}. 

The states of the system are described by 3 features in this illustrative example. All $2^3=8$ possible distinct characterizations of states form a set $S$. Using the features $A,B,C$ of Fig.~\ref{fig:Vendogram} in order to characterize the states, the set $S$ is given by $(A,B,C)$ with Boolean variables $A,B,C$, i.e., $$S=\{(0,0,0); (0,0,1); (0,1,0); (0,1,1); (1,0,0); (1,0,1); (1,1,0); (1,1,1)\},$$ 
which are the 8 different areas inside $\Omega$ visualized by the intersecting circles of the Venn diagram in Fig.~\ref{fig:Vendogram}.

For every subset $\Gamma\subseteq S$ of system states there is exactly one Boolean polynomial which exactly characterizes this subset (a one-to-one relation, \cite{Stone1936}). For example, the polynomial $A\cdot B +  C$ selects all system states in which either $A=1$ and $B=1$ exclusive or in which $C=1$. Multiplication means ``AND'' and addition means ``XOR''. $A\cdot B+  C$ selects the subset:  
$$\Gamma_{AB+C}=\{(0,0,1); (0,1,1); (1,0,1); (1,1,0)\}\subset S.$$

This means in our example: A subset $\Gamma_\gamma\subseteq S$ is identified with a Boolean polynomial $\gamma\in \mathbb{Z}/2\mathbb{Z}[A,B,C]$, such that for every element $x\in\Gamma_\gamma$ the Boolean polynomial $\gamma(x)$ provides the truth value $1$, whereas for every element $x\in S$ with $x\not \in \Gamma_\gamma$ the Boolean polynomial provides $\gamma(x)=0$.

Let us take transitions into account now. Two elements $x,x'\in S$ are related $x\sim x'$, if $x'$ is a direct successor of $x$ in at least one of our observed transitions.  Not every element of $S$ needs to be part of such a relation.  The {\em transition relations} $x\sim x'$ are not symmetric. The left elements of these relations provide the {\em set of predecessors} $\Pi\subseteq S$, whereas the right elements provide the {\em set of successors} $\Sigma\subseteq S$. 

For a general setting (with features $A,B,C,\ldots$) we show how a {\em set-based transition function} $\Phi$ can be constructed.  Let $\alpha\in \mathbb{Z}/2\mathbb{Z}[A,B,C,\ldots]$ be a Boolean polynomial of a subset $\Gamma_\alpha\subseteq S$ which can be restricted to a subset of $\Pi$, denoted as $\Pi_\alpha=\Pi \cap \Gamma_\alpha$. It is allowed that this subset $\Pi_\alpha$ is empty. Now we search for every successor of every element of $\Pi_\alpha$ in the observed transitions. Taking the union of these successors leads to the set $\Sigma_\alpha\subseteq S$. The result of $\Phi(\alpha)$ is the Boolean polynomial $\beta\in \mathbb{Z}/2\mathbb{Z}[A,B,C,\ldots]$ that exactly characterizes this subset $\Sigma_\alpha$. Especially, the polynomial $1$ characterizes the full set $S$ and $\Phi(1)$ characterizes the full set $\Sigma$.

Some evaluations of the set-based transition function $\Phi$ for our illustrative example are shown in Fig.\ref{fig:Vendogram} on the right. How did we construct them?  Let us consider a subset $\Gamma_\alpha=\{(0,1,0);(0,1,1);(1,1,0)\}$ with $\Pi_\alpha=\{(0,1,0)\}$, and $\Sigma_\alpha=\{(0,1,1)\}$. The Boolean polynomial $\alpha$, which ``selects'' $\Gamma_\alpha$ is 
\begin{equation*}
\alpha =  \underbrace{(A+  1)B(C+  1)}_{(0,1,0)} +  \underbrace{(A+  1)BC}_{(0,1,1)} +  \underbrace{AB(C+1)}_{(1,1,0)} =  B+ABC,
\end{equation*}
where the Boolean ring conditions $A\cdot A=A$ (idempotence) and $A+  A=0$ (inversion) are used. 
The Boolean polynomial $\beta$ which ``selects'' $\Sigma_\alpha$ is 
\begin{equation*}
\beta =  \underbrace{(A+  1)BC}_{(0,1,1)}  =  ABC+BC.
\end{equation*}
Thus, the outcome is $\Phi(\alpha)=\beta$, i.e.,  $\Phi(B+ABC)=ABC+BC$. This function $\Phi$ provides the solutions to our task to formulate statements like: {\em If a state with property $X$ occurs, then it is followed by a state with property $Y$}. It turns into: If a state with property $\alpha$ occurs, then it is followed by a state with property $\Phi(\alpha)$. In our illustrative example: If a state has property $B$ but not each of the properties $A$, $B$, and $C$, then it is followed by a state which has property $B$ and $C$ but not property $A$, because $\Phi(B+ABC)=ABC+BC$.

For every Boolean polynomial $\alpha$ we can write down a logical statement in this way, which provides $256$ different statements in our illustrative example.

\paragraph{Remark.}
The introduction of  the relation $\sim$ on $\Pi \times \Sigma$ implies that for each subset $\Gamma \subset S$ all corresponding successors $\Sigma$ are known. Analyzing ``observed transitions'' in practise means, that possibly some ``in principle observable'' transitions were not observed. This means that somehow the set of observed transitions is incomplete. The ``true'' transition function $\Phi$ can not simply be restricted in the sense of restricting an input domain of a function to a subset of this domain. Adding more transitions in Fig.~\ref{fig:Vendogram} would not change the input domain of $\Phi$ but it will change the mapping itself. In the following sections we will assume, that we want to extract the logical rules of the ``observed transitions'' as if the observation was complete. We will come back to this problem later in Sec.~\ref{sec:ideals} and we will propose a solution in terms of ``reduction to subsets''. Our analysis involves key ideas of temporal logic as introduced by~\cite{BaierKatoen2008}. Furthermore, the operator~$\Phi$ is algebraically analogous to structure-preserving transformations studied in universal algebra, particularly the role of polymorphisms in capturing relational invariants (\cite{BartoKozik2014,Barto2017}).

\subsection{Feature selection and dimension reduction}
\label{sec:featureselection}
The aim of applying feature selection to reduce the complexity of statements is to minimize the number of descriptors for characterizing the sets $X$ or $Y$ (\cite{GuyonElisseeff2003}). In contrast to statistical feature selection, the approach taken here relies on logical principles, connected to algebraic logic (\cite{DaveyPriestley2002,Graetzer2011}).  Let us consider the illustrative example again: If a state has property $B$, then it is followed by a state which has property $C$ but not property $A$ and $C$, because $\Phi(B)=AC+C$. We could also say: 
\begin{itemize}
\item If a state has property $B$, then it is followed by a state which does not have property $A$.
\item If a state has property $B$, then it is followed by a state which has property $C$.
\end{itemize}
In general, if we can factorize $\Phi(\alpha)=\beta$ into $\Phi(\alpha) =\beta_1\cdot\ldots\cdot\beta_k$, then every factor gives rise to a statement like: {If a state has property $\alpha$, then it is followed by a state which has property $\beta_i$.} In our case, the factorization is $\Phi(B)=(A+1)\cdot C$ which provides the above statements. In case of the set $Y$, a factorization of $\Phi(\alpha)$ into a product of ``supersets'' provides all possibilities of reducing the complexity of $Y$, i.e., to do feature selections for a given $\alpha$.  

In case of the set $X$, we can put more restrictions on $\alpha$ and still provide true statements. In general, if the statement ``If a state with property $\alpha$ occurs, then it is followed by a state with property $\Phi(\alpha)$'' is true, then also the statement  ``If a state with property $\alpha\cdot\gamma$ occurs, then it is followed by a state with property $\Phi(\alpha)$'' is true, i.e. $\Phi(\alpha\cdot \gamma)\cdot ( \Phi(\alpha)+1)=0$, where $\gamma$ can be any Boolean polynomial. 

In our illustrative example, we find $\Phi(BC+B+C)=AC+C$. By factorization of $AC+C$ into $(A+1)\cdot C$ and by multiplying $BC+B+C$ with either $B$ or $C$, we can formulate the following true statements using the fact that $B=B\cdot(BC+B+C)$ and $C=C\cdot(BC+B+C)$:
\begin{itemize}
\item If a state has property $B$, then it is followed by a state which has property $C$.
\item If a state has property $B$, then it is followed by a state which does not have property $A$.
\item If a state has property $C$, then it is followed by a state which has property $C$.
\item If a state has property $C$, then it is followed by a state which does not have property $A$.
\end{itemize} 
Feature selection for ``If a state with property $\alpha$ occurs, then it is followed by a state with property $\Phi(\alpha)$'' is possible by factorizing the Boolean polynomial $\Phi(\alpha)$ and/or by multiplication of $\alpha$ with any other Boolean polynomial in order to reduce the number of variables in these expressions.

\subsection{The arithmetic of $\Phi$}
Looking at the illustrative example again and having feature selection in mind, the aim of an analysis of the observed transitions could be to find a suitable ``simple'' $\alpha$ such that $\Phi(\alpha)$ can be factorized easily. The function value of $\Phi(A)$ is $ABC+AB+AC+BC+C$ which can not be factorized totally. The function value of $\Phi(1)$ is $ABC+AC+BC+B+C$ which also can not be factorized totally. However, we can observe that these two expressions share a lot of common monomials. If we add these two polynomials, then the common monomials cancel out via inversion and we get
\begin{equation*}
(ABC+AB+AC+BC+C)+(ABC+AC+BC+B+C) = AB+B 
\end{equation*}
which can be factorized into $(A+1)\cdot B$. Since $\Phi(A+1)=(A+1)\cdot B$, this factorization provides:
\begin{itemize}
\item If a state does not have property $A$, then it is followed by a state which does not have property $A$.
\item If a state does not have property $A$, then it is followed by a state which has property $B$.
\end{itemize}
However, is adding of the resulting polynomials equivalent to adding the input polynomials, i.e., is $\Phi(\alpha)+\Phi(\gamma)=\Phi(\alpha+\gamma)$ a general rule? For the special case of $\Phi(A)+\Phi(1)=\Phi(A+1)$ it is true, but for $\Phi(A)+\Phi(ABC)=AB\not= ABC+AB+AC+BC+C=\Phi(ABC+A)$ it is not true.  

What is the arithmetic of $\Phi$?
The empty set $\Gamma = \emptyset$ has no successors, therefore: $\Phi(0)=0$. $\Sigma$ represents the set of all successors, thus $\Gamma_{\Phi(1)}=\Sigma$. Thus, $\Phi(1)=1$ can not be assured in general.
Let us first recall the definition of a ring endomorphism (without the condition $\Phi(1)=1$).  It can not be assured that a set-based transition function $\Phi$ for a given set of transition relations is a ring endomorphism in general (\cite{Graetzer2011}), but we will work out one condition in the next sections which leads to such an endomorphism.

\begin{definition}
Given a ring $R$. A mapping ${\Psi}:R\rightarrow R$ is a {\em ring endomorphism} iff (i) ${\Psi}(\alpha\cdot \beta)={\Psi}(\alpha)\cdot {\Psi}(\beta)$ and 
(ii) ${\Psi}(\alpha +  \beta)={\Psi}(\alpha)+ {\Psi}(\beta)$ for all $\alpha,\beta \in R$.
\end{definition}

General set-based transition functions $\Phi$ have a weaker arithmetic concerning multiplication and summation. We will show later that the following definition applies for set-based transition functions $\Phi$.

\begin{definition}
Given a ring $R$. A mapping ${\Psi}:R\rightarrow R$ with ${\Psi}(0)=0$ has the {\em Boole-Koopman property} iff (i) ${\Psi}(\alpha\cdot \beta)\cdot {\Psi}(\alpha\cdot \beta)={\Psi}(\alpha\cdot \beta)\cdot {\Psi}(\alpha)\cdot {\Psi}(\beta)$ and 
(ii) ${\Psi}(\alpha\cdot \beta +  \alpha +  \beta)={\Psi}(\alpha) \cdot {\Psi}(\beta) +  {\Psi}(\alpha)+  {\Psi}(\beta)$ for all $\alpha,\beta \in R$.
\end{definition}

Indeed this is a weaker condition than being a ring endomorphism. The following statement clarifies this. 

\begin{proposition}
Every ring endomorphism ${\Psi}:R\rightarrow R$ of a ring $R$ has the Boole-Koopman property. 
\end{proposition}

{{\bf Proof.} Given a ring endomorphism ${\Psi}:R\rightarrow R$, then ${\Psi}(0)=0$. Furthermore, multiplying the valid equation ${\Psi}(\alpha\cdot \beta)={\Psi}(\alpha)\cdot {\Psi}(\beta)$ with ${\Psi}(\alpha\cdot \beta)$ on both sides provides the first (i) condition of a Boole-Koopman property. The second (ii) condition  is proven by ${\Psi}(\alpha\cdot \beta +  \alpha +  \beta)={\Psi}(\alpha\cdot \beta) +  {\Psi}(\alpha +  \beta)={\Psi}(\alpha) \cdot {\Psi}(\beta) +  {\Psi}(\alpha)+  {\Psi}(\beta)$. $\Box$}

\begin{proposition}\label{pro:BK}
Every set-based transition function $\Phi: \mathbb{Z}/2\mathbb{Z}[A,B,C,\ldots]\rightarrow \mathbb{Z}/2\mathbb{Z}[A,B,C,\ldots]$ acting on the Boolean ring $\mathbb{Z}/2\mathbb{Z}[A,B,C,\ldots]$ has the Boole-Koopman property. 
\end{proposition}

{{\bf Proof.} It is easy to see that ${\Phi}(0)=0$. In a Boolean ring $\mathbb{Z} /2\mathbb{Z}[A,B,C,\ldots]$ we can rewrite the first (i) condition of a Boole-Koopman property that needs to be shown as ${\Phi}(\alpha\cdot \beta)={\Phi}(\alpha\cdot \beta)\cdot {\Phi}(\alpha)\cdot {\Phi}(\beta)$, because Boolean rings are idempotent. The successor set $\Sigma_{\alpha}$ is a superset of $\Sigma_{\alpha\cdot\beta}$. Thus, the intersection is $\Sigma_{\alpha\cdot \beta}=\Sigma_{\alpha\cdot\beta}\cap \Sigma_{\alpha}$. The same argument can be used for $\Sigma_\beta$ which then provides  $\Sigma_{\alpha\cdot \beta}=\Sigma_{\alpha\cdot\beta}\cap \Sigma_{\alpha}\cap \Sigma_\beta$. This shows (i). For showing the second (ii) condition one has to understand that $\alpha\cdot \beta+  \alpha+  \beta$ is the arithmetic way to express the union set of $\Gamma_\alpha$ and $\Gamma_\beta$. Thus, $\Pi_{\alpha\cdot\beta+ \alpha+ \beta}=\Pi\cap(\Gamma_\alpha\cup\Gamma_\beta)=\Pi_\alpha\cup\Pi_\beta$. In this case, the successor set is also a union set of $\Sigma_\alpha$ and $\Sigma_\beta$ expressed by ${\Phi}(\alpha) \cdot {\Phi}(\beta) +  {\Phi}(\alpha)+ {\Phi}(\beta)$ which completes the proof. $\Box$}

In our illustrative example we can see that $\Phi(B)=AC+C$ and $\Phi(C)=ABC+AC+BC+C$. Thus for the union of $B$ and $C$, we use the Boole-Koopman condition  
$$\Phi(B\cdot C+B+C)=\Phi(B)\cdot \Phi(C)+\Phi(B)+\Phi(C)$$ to show that this function value is 
\begin{eqnarray*}
&&  \Phi(B\cdot C+B+C)\cr
&=& (AC+C)\cdot(ABC+AC+BC+C) + (AC+C) + (ABC+AC+BC+C) \cr 
&=& (ABC+AC+BC+C)+(AC+C)+(ABC+AC+BC+C)\cr
&=&AC+C = (A+1)\cdot C.
\end{eqnarray*}
We have already used this result in the last section. This calculation shows that the last four statements in section \ref{sec:featureselection} are true.  

\section{Combining the ideas of Boole and Koopman}\label{sec:endo}

The set-based transition function $\Phi$ shares some conceptual properties with a Koopman operator of a dynamical process (\cite{Koopman1931}). To construct the Koopman operator $\cal K$ of a dynamical process a coordination of the set of states $\Omega$ is needed. Each state of the system is thus represented as a point $x\in \Omega$. Now take a function $f:\Omega\rightarrow\mathbb{C}$, i.e each state $x$ is assigned a value $f(x)\in\mathbb{C}$. The action of the Koopman operator on such a function $f$ is calculated as follows: ${\cal K}f$ is again a function that assigns to each state $x\in \Omega$ the conditional expectation value $({\cal K}f)(x):=\mathbb{E}[f(x') \,|\, x\sim x']$. What is the expected (average) function value, if we ``start'' our observation at $x$ and proceed one step? This means, we apply a statistical approach by counting transitions of observation data (\cite{Ulam1964, Li1976}). 

{\em {\bf Example 1  } To start with a ``bad example'', let us imagine a system that has evolved as follows: $x_1\rightarrow x_2 \rightarrow x_3\rightarrow x_4 \rightarrow x_5 \rightarrow x_6$. Imagine that is all we have observed. Now, if we assume that each state in this ``trajectory'' is a separate point in $\Omega$, we get the following observation-based estimate of the Koopman operator:
\begin{equation}
{\cal K}=\begin{pmatrix}
0 & 1 & 0 & 0 & 0 & 0 \cr
0 & 0 & 1 & 0 & 0 & 0 \cr
0 & 0 & 0 & 1 & 0 & 0 \cr
0 & 0 & 0 & 0 & 1 & 0 \cr
0 & 0 & 0 & 0 & 0 & 1 \cr
\textcolor{lightgray}{0} & \textcolor{lightgray}{0} & \textcolor{lightgray}{0} & \textcolor{lightgray}{0} & \textcolor{lightgray}{0} & \textcolor{lightgray}{0} \cr
\end{pmatrix},
\end{equation}
where the last row can be regarded as ``unknown'' or ``arbitrary''. It is modeled as $0$-row here.
Koopman operators on a finite set $\Omega$ of states are represented by a matrix. The entries of this matrix correspond to conditional transition probabilities between the elements of $\Omega$. The ``bad example'' simply provides the relation $({\cal K}f)(x_i)= f(x_{i+1}),$ for $i=1,\ldots,5,$ and $({\cal K}f)(x_6)=0$, which does not include any further information about the evolution of the system. }

The actual gain in knowledge is not to be found in just regarding the chain $x_1\rightarrow x_2 \rightarrow x_3\rightarrow x_4 \rightarrow x_5 \rightarrow x_6$, but it is found in the coordination of the system states. It is important to work out the substantial changes during the process. The repeated occurrence of points in $\Omega$ along a trajectory is crucial for the statistical relevance of the operator $\mathcal{K}$. When estimating $\mathcal{K}$ based on observations, it is essential to account for the frequency of transitions from $x$ to $x'$. These transition frequencies directly determine the entries of the matrix representation of $\mathcal{K}$. If certain requirements are met, then the Koopman operator provides particularly valuable information: $\cal K$ is a linear operator, it has eigenvalues $\lambda$ and eigenfunctions $\hat{f}$ with ${\cal K}\hat{f}=\lambda\hat{f}$. Especially, the case of a self-adjoint operator $\cal K$ is connected to real valued spectra (\cite{Halmos1963}). $\hat{f}$ may be used in order to identify ``persistent subsets'' of the system and $\lambda$ provides ``feature timescales''. The following consideration is the background of this analysis: if there is a function $\chi:\Omega\rightarrow \{0,1\}$ in the Koopman operator setting that is the feature function of a subset of $\Omega$ and that is an eigenfunction of $\cal K$ with eigenvalue 1, then this subset is persistent with respect to the process. If the process begins in this subset, the succeeding system states are also in this subset. The Koopman operator is often analyzed in this sense. Linear combinations of feature functions of subsets of $\Omega$ are used to provide approximations of eigenfunctions of $\cal K$. In principle, we think of $\cal K$ as an operator which acts on (fuzzy) subsets of $\Omega$. This concept is closely related to transfer-operator based methods for identifying fuzzy metastable or coherent sets  (\cite{DeuflhardWeber2005, Froyland2005}).
In the case study in Sec.~\ref{sec:casestudy}, a respective membership function $\chi:\Omega\rightarrow [0,1]$ is computed on the basis of the estimated Koopman operator of a biochemical process (\cite{rabben2020isokann, SikorskiRiberaBorrellWeber2024}). It is combined with Boolean polynomial analysis.  Mathematics makes complex relationships computable by exploiting the algebraic laws of the objects under consideration. In Koopman theory, $\cal K$ is a linear operator (\cite{Koopman1931,Mezic2005,Brunton2016,Klus2018}). By knowing the images ${\cal K} f_i$ of some functions $f_i$, one knows all images of all linear combinations of these functions.

{\em {\bf Example 2  } In Fig.~\ref{fig:tree} the observation of a system changing over time is modeled. A process that develops or can develop in different directions is modeled by a tree. For example, a starting point $x_1\in \Omega$ can either lead to system state $x_2$ or to a system state $x_3$. Whereas, both of them again lead to two possible next steps. In the end we have $7$ system states organized as a tree shown in Fig.~\ref{fig:tree}.
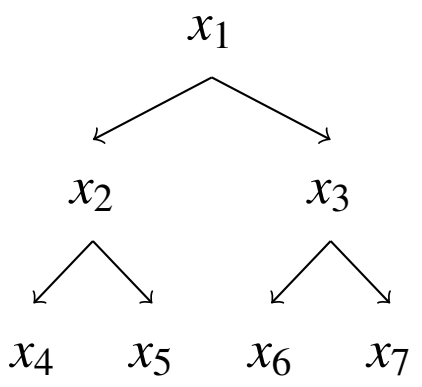
\begin{figure}
\centering
\begin{forest}{for tree={edge={->}}}
[$x_1$ [$x_2$[$x_4$][$x_5$]] [$x_3$[$x_6$][$x_7$]]]
\end{forest}
\caption{\label{fig:tree}A tree structure of {\em possible developments} which succeed after system state $x_1$ -- the ``essence'' of Markovianity.}
\end{figure}
The corresponding Koopman operator of these observed system changes needs a quantification, how likely it is to either see $x_2$ or $x_3$ after $x_1$. If we assume equal conditional probabilities in all cases, we arrive at
\begin{equation}
{\cal K}=\begin{pmatrix}
0 & 0.5 & 0.5 & 0 & 0 & 0 & 0\cr
0 & 0 & 0 & 0.5 & 0.5 & 0 & 0\cr
0 & 0 & 0 & 0 & 0 & 0.5 & 0.5\cr
\textcolor{lightgray}{0} & \textcolor{lightgray}{0} & \textcolor{lightgray}{0} & \textcolor{lightgray}{0} & \textcolor{lightgray}{0} & \textcolor{lightgray}{0} & \textcolor{lightgray}{0}\cr
\textcolor{lightgray}{0} & \textcolor{lightgray}{0} & \textcolor{lightgray}{0} & \textcolor{lightgray}{0} & \textcolor{lightgray}{0} & \textcolor{lightgray}{0} & \textcolor{lightgray}{0}\cr
\textcolor{lightgray}{0} & \textcolor{lightgray}{0} & \textcolor{lightgray}{0} & \textcolor{lightgray}{0} & \textcolor{lightgray}{0} & \textcolor{lightgray}{0} & \textcolor{lightgray}{0}\cr
\textcolor{lightgray}{0} & \textcolor{lightgray}{0} & \textcolor{lightgray}{0} & \textcolor{lightgray}{0} & \textcolor{lightgray}{0} & \textcolor{lightgray}{0} & \textcolor{lightgray}{0}\cr
\end{pmatrix}.
\end{equation}
The entries of this matrix correspond to conditional transition probabilities between the elements of $\Omega$. Again, this matrix does not meet the conditions that would be important for a meaningful Koopman operator analysis.}

In order to estimate the entries of the matrix representation of $\cal K$ based on sampling observations, a sufficient statistics using sufficiently many observed transitions is important for the substantiation of statistical information (\cite{KloedenRasmussen2011, Mezic2005,Brunton2016}). $\Phi$ extends the linearization idea of Koopman to the case of only a few observed transitions with insufficient statistics which does not allow for a reasonable construction of $\cal K$. 

In analogy to Koopman acting on subsets of $\Omega$, the set-based transition function $\Phi$ operates on subsets of $S$. The novelty in this article is to make use of the algebraic structure of the set of subsets of $S$. Therefore we denoted the arithmetic properties of $\Phi$ as Boole-Koopman properties. The introductory example of an observation of the type $x_1\rightarrow x_2 \rightarrow x_3\rightarrow x_4 \rightarrow x_5 \rightarrow x_6$ with different system states will turn out to be a ''good example''. This will be an example of an evolution in which $\Phi$ is a ring endomorphism. In this case, the action of $\Phi$ on all elements of $\mathbb{Z}/2\mathbb{Z}[A,B,C,\ldots]$ can be derived from only knowing some input-output-relations of $\Phi$, namely for all descriptors, i.e., $\Phi(1), \Phi(A), \Phi(B), \Phi(C), \ldots$

\subsection{Turning $\Phi$ into a ring homomorphism}

It will turn out that $\Phi$ is a ring endomorphism if every state in $S$ has at most one antecedent state in $S$. In our visualization in Fig.~\ref{fig:Vendogram}, this condition is reflected by the requirement that, for each of the $8$ ``areas,'' only a single ``arrow'' is permitted to point into it. The processes in Example 1 and in Fig.~\ref{fig:tree} also lead to ring homomorphisms $\Phi$, if every state $x_i\in \Omega$ is part of a different set-based state in $S$. 
   
\begin{theorem} \label{th:1}
If the transition relation ``$\sim$'' is a mapping $m:\Sigma\rightarrow \Pi$ (i.e. the transition relation $\sim\subseteq\Pi\times\Sigma $  is left-unique), then the associated set-based transition function ${\Phi}:\mathbb{Z}/2\mathbb{Z}[A,B,C,\ldots]\rightarrow \mathbb{Z}/2\mathbb{Z}[A,B,C,\ldots]$ is a ring endomorphism.
\end{theorem}

{{\bf Proof.} Let $m^{-1}$ denote the pre-image of $m$. Multiplication represents the computation of intersections. The first condition can be shown as follows:
\begin{eqnarray*}
{\Phi}(\alpha)\cdot {\Phi}(\beta) & \hat{=} & \Sigma_\alpha \cap \Sigma_\beta \cr
&=& m^{-1}(\Pi_\alpha) \cap m^{-1}(\Pi_\beta)\cr
&=& m^{-1}(\Pi_\alpha \cap \Pi_\beta)\cr
&=& m^{-1}(\Pi\cap\Gamma_\alpha\cap \Gamma_\beta)\cr
&=& m^{-1}(\Gamma_\alpha\cap\Gamma_\beta)\cr
&\hat{=}& {\Phi}(\alpha\cdot\beta).
\end{eqnarray*}
In the same way the second condition can be shown using symmetric set differences:
\begin{eqnarray*}
{\Phi}(\alpha)+  {\Phi}(\beta) & \hat{=} & (\Sigma_\alpha \cup \Sigma_\beta)\setminus (\Sigma_\alpha \cap \Sigma_\beta) \cr
&=& (m^{-1}(\Pi_\alpha) \cup m^{-1}(\Pi_\beta))\setminus (m^{-1}(\Pi_\alpha) \cap m^{-1}(\Pi_\beta))\cr
&=& m^{-1}(\Pi_\alpha\cup\Pi_\beta)\setminus m^{-1}(\Pi_\alpha\cap \Pi_\beta)\cr
&=& m^{-1}((\Pi_\alpha\cup\Pi_\beta)\setminus(\Pi_\alpha\cap \Pi_\beta))\cr
&=& m^{-1}(\Pi\cap((\Gamma_\alpha\cup\Gamma_\beta)\setminus(\Gamma_\alpha\cap \Gamma_\beta)))\cr
&=& m^{-1}((\Gamma_\alpha\cup\Gamma_\beta)\setminus(\Gamma_\alpha\cap \Gamma_\beta))\cr
&\hat{=}& {\Phi}(\alpha + \beta).
\end{eqnarray*} $\Box$}

\subsection{Mathematical motivation for choice and for definition of features}\label{sec:proof}
\begin{figure}[htb]
\centering
\includegraphics[width=0.6\textwidth]{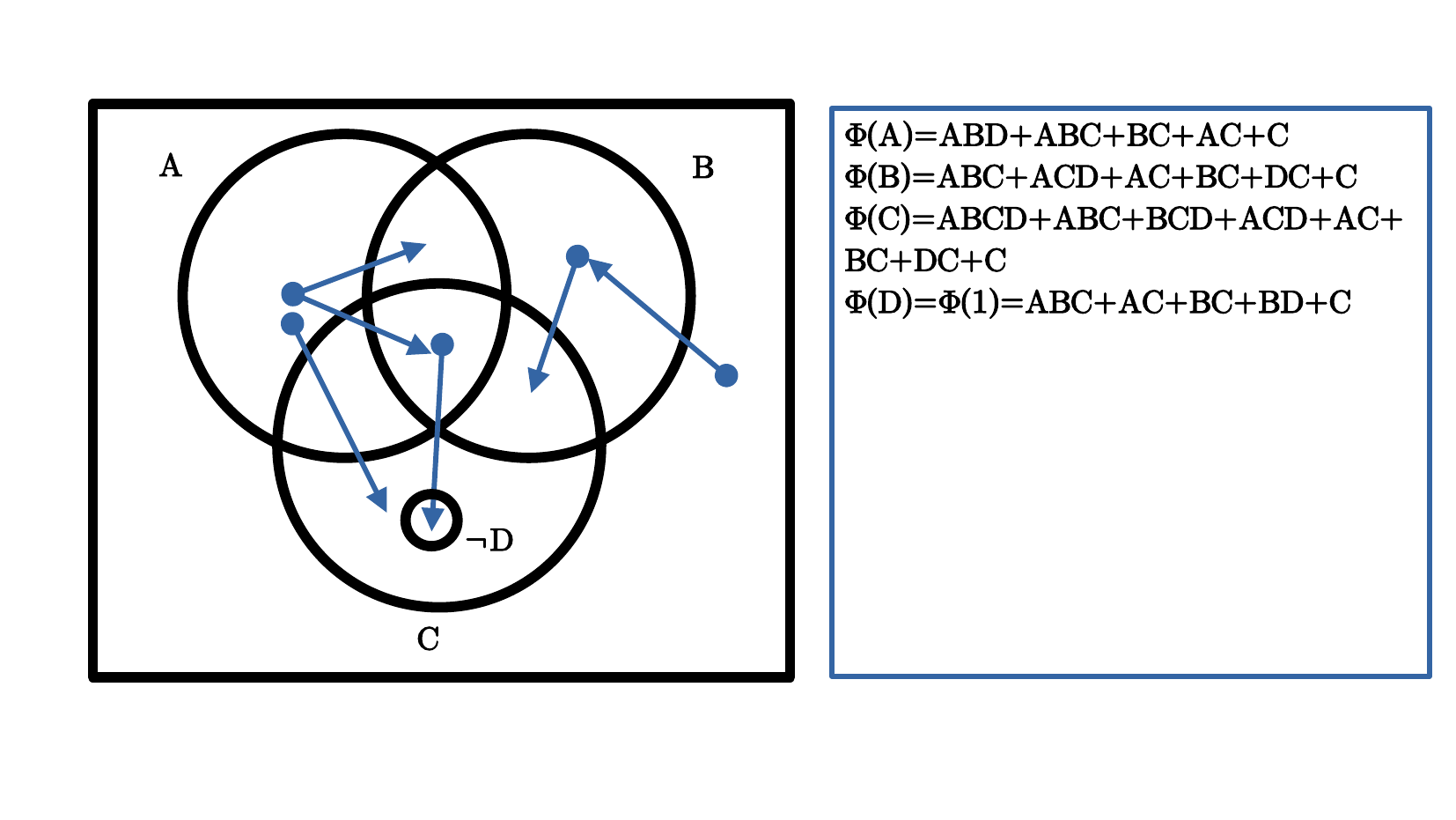}
\caption{\label{fig:VendogramD}Compared to Figure \ref{fig:Vendogram}, we have added a new feature $D$. In this case, $\urcorner D$ means that the states in this subset do not have feature $D$. Now, every arrow ``ends'' in a different subset. The transition relation $\sim$ is a mapping $m:\Sigma \rightarrow \Pi$. Thus, $\Phi$ is a ring homomorphism. The given evaluations of $\Phi$ are sufficient to compute all function values of $\Phi$.}
\end{figure}

Having in mind that $\sim$ should become a mapping, we can reach this situation by changing the sets $A, B,$ and $C$ accordingly or by adding new features. In Fig.~\ref{fig:VendogramD} an additional feature $D$ is used to turn $\sim$ into a mapping  $m:\Sigma \rightarrow \Pi$. A second mathematical motivation for the choice of variables is to enable for finding a polynomial $\alpha$ such that $\Phi(\alpha)$ allows for factorization (for feature selection, cf. \cite{Hopcroft2006, GuyonElisseeff2003, DaveyPriestley2002}). 

{\em{\bf Example 3 } Imagine the given ``end states'' in $\Omega$ can be discriminated on the basis of $4$ features $A, B, C, D$ like in Fig.~\ref{fig:VendogramD}. We have already seen, that the mapping $\Phi$ is a ring endomorphism in this case. This mapping is fully defined by the following images:
\begin{eqnarray*}
A'&:=&{\Phi}(A)= ABD + ABC + BC + AC + C,\cr
B'&:=&{\Phi}(B)= ABC + ACD + AC + BC + CD + C,\cr
C'&:=&{\Phi}(C)= ABCD + ABC + BCD + ACD + AC + BC + CD + C,\cr
D'&:=&{\Phi}(D)= ABC + AC + BC + BD + C\cr
1'&:=&{\Phi}(1)= ABC + AC + BC + BD + C.
\end{eqnarray*}
Having these 5 equations at hand, we can construct arbitrary images of $\Phi$.  For example, the image of $\Phi(B+D)$ is $\Phi(B+D)=\Phi(B)+\Phi(D)=B'+D'=ACD + BD + CD$ which allows for a factorization $\Phi(B+D)=D\cdot(AC+B+C)$. 

This construction of arbitrary images is only possible because $\Phi$ is a ring endomorphism. The above equations can be transformed into:
\begin{eqnarray*}
0 &=& A' + ABD + ABC + BC + AC + C,\cr
0 &=& B' + ABC + ACD + AC + BC + DC + C,\cr
0 &=& C' + ABCD + ABC + BCD + ACD + AC + BC + DC + C,\cr
0 &=& D' + ABC + AC + BC + BD + C\cr
0 &=& 1' + ABC + AC + BC + BD + C.
\end{eqnarray*}
These are Boolean polynomials in the nine variables $A, B, C, D, A', B', C', D', 1'$. 
These equations do not include more information than already given by Fig.~\ref{fig:VendogramD}. It just transforms this information into a small number of equations that generate all rules about transitions of the underlying process which do not contradict the observations.}

\begin{corollary}\label{th:BK}
Given a chain-like or tree-like evolution of a system and given that we have $N$ different states in total (no repetition). One needs at least $M\geq\log_2(N)$ $\{0,1\}$-features to discriminate between all these $N$ system states. Given these features, one needs exactly $M+1$ Boolean polynomial equations with $2M+1$ Boolean variables to characterize the full process.  
\end{corollary}

The corollary combines all our results leading to an important implication for research. Logical rules about transition features of a Markov process can be expressed by equations of Boolean polynomials under certain conditions. The set of all logical rules which can be derived from the analysis of the process is given by the ideal generated by the $M+1$ Boolean polynomial equations.

{\em {\bf Example 4 } An observed evolution with $N=20$ system states needs at least $M=5$ features to discriminate between all these states. $M=5$ would lead to $6$ equations with $11$ Boolean variables to describe the whole process.}

{\em{\bf Example 5 } If we ask for the set of all logical rules which can be derived from the analysis of the process in Example 3 on the basis of the given features $A,B, C$, and $D$, then the answer is: the five equations generate the searched for ideal 
\begin{eqnarray*}{\cal I}_p&=&\langle A' + ABD + ABC + BC + AC + C, \cr
&&B' + ABC + ACD + AC + BC + DC + C,\cr
&&C' + ABCD + ABC + BCD + ACD + AC + BC + DC + C, \cr
&&D' + ABC + AC + BC + BD + C, \cr
&&1' + ABC + AC + BC + BD + C \rangle.
\end{eqnarray*}
This ideal consists exactly of all  equations that can be generated based on the observations of the process including primed and unprimed variables. The five polynomials are a basis of this ideal.
}

The generating polynomials of the said ideal provide equations of the form [variable'= Boolean polynomial in ``unprimed variables'']. In order to establish the completeness of the ideal in terms of the construction of images of $\Phi$, one has to show that the ideal ${\cal I}_p$ also provides: multiplying/adding two ``primed variables (or expressions)'' results in the product/sum of the corresponding ``unprimed polynomials''. 

\begin{theorem} \label{th:2}
If the conditions of Theorem \ref{th:1} hold and an ideal ${\cal I}_p$ is constructed by the $\Phi$-images of the variables $A,B,C,\ldots$ and by $1'=\Phi(1)$ like shown above, then for a given polynomial $\alpha$ in the variables $A,B,C,\ldots$ (and eventually including the constant $1$) the ideal includes the polynomial $\alpha'+\Phi(\alpha)\in{\cal I}_p$, where $\alpha'$ symbolizes the polynomial $\alpha$ replacing every ``unprimed'' variable (and $1$) by the ``primed'' variable.
\end{theorem}

{\bf Proof:}  
A polynomial can be written as a sum of products of variables. Therefore we show the statement of the theorem first for sums and factors of two variables in ${\cal I}_p$. {\bf For sums:} Given two elements 
\begin{equation}\label{eq:gens}
A'+S_1\in{\cal I}_p \quad B'+S_2 \in{\cal I}_p, 
\end{equation}
where $S_1,S_2$ are Boolean polynomials in ``unprimed variables'', we can conclude that $(A'+S_1) + (B'+S_2)\in {\cal I}_p$, thus $(A'+B')+ (S_1+S_2)\in {\cal I}_p$ with $\Phi(A+B)=S_1+S_2$ according to Theorem \ref{th:1}.

{\bf Now for multiplications:} Given the two elements in (\ref{eq:gens}), we can conclude that 
\begin{equation}\label{eq:oneinI}
  A'B'+B'S_1+ A'S_2 + S_1S_2= (A'+S_1)(B'+S_2)\in{\cal I}_p,
\end{equation}
because it is the product of $A'+S_1\in{\cal I}_p$ with a polynomial $B'+S_2$. By (\ref{eq:gens}), we can also see that 
\begin{eqnarray}\label{eq:twoinI}
 A'B'+B'S_1 &=& (A'+S_1)\,B' \in{\cal I}_p,\cr
 A'B'+A'S_2 &=& (B'+S_2)\,A' \in{\cal I}_p.
\end{eqnarray}
Adding the expressions in (\ref{eq:twoinI}) leads to another polynomial which is element of ${\cal I}_p$, namely $B'S_1+A'S_2\in{\cal I}_p$. Adding this polynomial to (\ref{eq:oneinI}) leads to $A'B'+S_1S_2\in{\cal I}_p$ with the desired result $\Phi(AB)=S_1S_2$ from Theorem \ref{th:1}. The proof is completed by an inductive argument and by regarding $A'$ and $B'$ as general ``primed'' polynomial expressions. $\Box$

Thus, an ideal ${\cal I}_p$ generated by the images of the features $A,B,C,\ldots$ (and by $1$) with regard to $\Phi$ is the algebraic structure which provides all constructable statements of the form ``$\Phi(\alpha)$ are the possible outcomes in conditions $\alpha$'' in the case of a mapping $m:\Sigma\rightarrow \Pi$. 

\section{Beyond Koopman}\label{sec:BeKo}

Logical statements about the observed process can be more complex than just ``$\alpha$ turns into $\Phi(\alpha)$'' or ``$f(x)$ on average turns into $({\cal K}f)(x)$''.  Look at the example in Fig.~\ref{fig:VendogramD} again. A possible logical statement which is not contradicted by observation is: ``If the process starts in $A$ but does not end in $B$, then it will end in $C$.'' On the basis of the equations which have been introduced in Example 3, this statement can be derived by the following computation using factorization in the last row:
\begin{eqnarray}\label{eq:beyondK}
A'\,(1+B) &=& (ABD+ABC+BC+AC+C)(1+B)\cr
          &=& ABD + ABC + BC +AC +C +ABD + ABC + BC + ABC+ BC\cr
          &=& ABC + BC + AC + C\cr
          &=& C\,(AB+A+B+1).
\end{eqnarray}
The first factor $C$ provides the given logical statement. The second factor $AB+A+B+1$ provides a further logical statement: ``If a process starts in $A$ and does not end in $B$, then it does not end in the union set of $A$ and $B$.'' In the previous sections, feature selection of ``$\alpha$ turns into $\Phi(\alpha)$'' only allows for factorization of the polynomial $\Phi(\alpha)$ and/or multiplication of $\alpha$ with an arbitrary polynomial. In  (\ref{eq:beyondK}), however, we multiplied $A'=\Phi(A)$ with an ``unprimed'' polynomial $1+B$ and then factorized the result. We have to put this factor $1+B$ into the ``if-clause'' of our logical statement. Since we can not ``divide'' the two sides of equation (\ref{eq:beyondK}) by the factor $1+B$, we can not separate the primed and unprimed variables and thus, our logical statement is beyond ``$\alpha$ turns into $\Phi(\alpha)$'': although the Boolean polynomial $A'\,(B+1)+C\,(AB+A+B+1)$ is an element of the ideal ${\cal I}_p$ constructed in Example 5, it can not be used to ``compute'' the output of a function $\Phi$, because after expansion of the brackets a monomial $A'B$ remains which is not purely primed or unprimed. 

Moreover, note that the possibility to use the ${\cal I}_p$ for computing the outcomes of $\Phi$ like in Example 5 depends on the properties of the relations $x \sim x'$. 

\subsection{The construction of a principal ideal $\cal I$}\label{sec:remark2}

Going back to the situation of Fig.~\ref{fig:Vendogram}, the mapping $\Phi$ for this example is not a ring homomorphism. An ideal which would be generated by the images of the features $A,B, C$ and by $1$ according to the procedure in Example 5 would not allow for the construction of all images of $\Phi$ in the case of Fig.~\ref{fig:Vendogram}. However, the task is similar to the derivation in Example 3. We want to find all polynomials $\alpha$ which meet the equation $\alpha=0$ for all observed transitions using the primed and unprimed Boolean variables defined by the features $A,B,C$ and by the images $A',B',C'$ of the features. The variable $1'$ will not be used here. These polynomials $\alpha$ will provide  logical statements about the process which are not contradicted by the observed transitions.

The set of polynomials which evaluate to $0$ form an algebraic variety. This set has the structure of an ideal which will be denoted as $\cal I$. Ideals over finite Boolean rings are principal ideals. In Tab.~\ref{tab:variety}, it is explained how the generator of this principal ideal is constructed (\cite{Klasse2025}). The generating polynomial in our example is $\sigma=A'B'C'B + A'B'ABC + A'B'AC + A'B'BC + A'B'B + A'B'C + A'C'AC + A'C'B + A'C'C + A'AC + A'B + A'C + B'C'AB + B'C'B + B'AB + B'B + C'ABC + C'AB + C'BC + C'B + ABC + AB + BC + B + 1$. The ideal $\cal I$ consists of $288230376151711744$ elements which is more than 200 quadrillion different elements. All these elements can be found by multiplying arbitrary Boolean polynomials in the six given variables $A,B,C,A',B',C'$ with $\sigma$. 

\begin{table}[h]
\caption{\label{tab:variety}Construction of the generator of the ideal $\cal I$ in  the example of Fig.~\ref{fig:Vendogram}. Every different transition in Fig.~\ref{fig:Vendogram} is described in the first six columns by its starting point and by its end point via checking the assignment with regard to the features. In the ``selecting polynomial''-column, these assignments lead to different Boolean polynomials having truth value $1$ if and only if the Boolean variables are set according to the $\{0,1\}$-pattern of the corresponding transition. Adding all these polynomials leads to a polynomial $\overline{\sigma}$ which has truth value $1$ if and only if the Boolean variables are set according to one of the observed transitions. $\sigma=1+\overline{\sigma}$ is the generator of $\cal I$. The truth value of this polynomial is $1$ if and only if the setting of the Boolean variables corresponds to a non-observed $\{0,1\}$-pattern. For every observed pattern, the truth value of $\sigma$ is $0$.}
\centering
\begin{tabular}{|c||c|c|c|c|c|c||l|l|}
\hline
& \multicolumn{3}{|c|}{start} & \multicolumn{3}{|c||}{end} & & \cr 
\cline{2-7}
No. & A' & B' & C' & A & B & C & selecting polynomial& remainder\cr 
\hline \hline
1 & 1 & 0 & 0 & 1 & 1 & 0 & A'(B'+1)(C'+1)AB(C+1)&AC +A\cr
2 & 1 & 0 & 0 & 1 & 1 & 1 & A'(B'+1)(C'+1)ABC&AC\cr
3 & 1 & 0 & 0 & 0 & 0 & 1 & A'(B'+1)(C'+1)(A+1)(B+1)C&C'+B+1\cr
4 & 1 & 1 & 1 & 0 & 0 & 1 & A'B'C'(A+1)(B+1)C&C'\cr
5 & 0 & 1 & 0 & 0 & 1 & 1 & (A'+1)B'(C'+1)(A+1)BC&AC+B+C+1\cr
6 & 0 & 0 & 0 & 0 & 1 & 0 & (A'+1)(B'+1)(C'+1)(A+1)B(C+1)&AC+A+C+1\cr
\hline
\end{tabular}
\end{table}

For example, like in the last section, the polynomial $A'\,(B+1)+C\,(AB+A+B+1)$ is an element of $\cal I$. This means that always $A'\,(B+1)+C\,(AB+A+B+1)=0$ each time we set the six truth values according to a row of Tab.~\ref{tab:variety}. From this element of $\cal I$ we can derive the equation $A'\,(B+1)=C\,(AB+A+B+1)$ which provides the discussed logical statements about the process. 

\paragraph{Remark.} We provided the exact number of elements of ${\cal I}$: an ideal is closed with regard to special algebraic transformations of the generators. Given an ideal which is generated by the polynomials $\sigma_1,\ldots,\sigma_n$, the generators select subsets of $\{0,1\}$-patterns, i.e. for which they evaluate to $1$. Adding polynomials of the ideal corresponds to symmetric set differences of these subsets. Multiplying an element of the ideal with a polynomial leads to a restriction of the respective subset. This means an ideal which is generated by $\sigma_1,\ldots,\sigma_n$ comprises of all polynomials which select subsets of the union set of all patterns which are selected by the generators. ${\cal I}$ comprises of all polynomials which select subsets of non-observed transitions (representation ideas of \cite{Stone1936, DaveyPriestley2002}). 

\subsection{From ideal $\mathcal{I}_p$ to the ideal $\cal I$} \label{sec:ideals}
Take a look at the generators of ideal ${\cal I}_p$ in Example 5 again. The structure of these elements is [variable’= Boolean
polynomial in ``unprimed variables'']. These generators would completely change if we add new observed transitions (additional arrows) to Fig.~\ref{fig:VendogramD}.  This is remarked in Sec.\ref{sec:remark}. Table \ref{tab:varietyD} shows all transitions of Fig.~\ref{fig:VendogramD}. By construction, the generating polynomials of ${\cal I}_p$ evaluate to zero when we set truth values of the variables according to a row of that table, e.g., the polynomial $A'+ABD+ABC+BC+AC+C$ is zero for all variable settings according to the rows of Tab.~\ref{tab:varietyD}. The generating polynomial $1'+ABC+AC+BC+BD+C$ is an exception, simply because there is no variable $1'$ in Tab.~\ref{tab:varietyD}. However this last polynomial also means, that $ABC+AC+BC+BD+C$ represents the whole set $\Sigma=\Gamma_{\Phi(1)}$ of successors. Let us regard the polynomial $1+\Phi(1)$, i.e. $1+ABC+AC+BC+BD+C$. This polynomial is zero for all rows of Tab.~\ref{tab:varietyD}, because $1+\Phi(1)$ characterizes {\em exactly} the set of non-observed end points. Thus, the polynomial $1+\Phi(1)$ evaluates to $1$ for all non-observed end points and to $0$ for all observed ones. This also means that $1+\Phi(1)\in{\cal I}$ and in the general case of $1'\not= 1$ we get $1+\Phi(1)\not\in{\cal I}_p$, because $1'+\Phi(1)\in{\cal I}_p$. The two ideals are different in general. 
\begin{table}[h]
\caption{\label{tab:varietyD} Every different transition in Fig.~\ref{fig:VendogramD} is described by its starting point and by its end point via checking the assignment with regard to the features.}
\centering
\begin{tabular}{|c||c|c|c|c|c|c|c|c||}
\hline
& \multicolumn{4}{|c|}{start} & \multicolumn{4}{|c||}{end}  \cr 
\cline{2-9}
No. & A' & B' & C' & D' & A & B & C & D\cr 
\hline \hline
1 & 1 & 0 & 0 & 1 & 1 & 1 & 0 & 1\cr
2 & 1 & 0 & 0 & 1 & 1 & 1 & 1 & 1\cr
3 & 1 & 0 & 0 & 1 & 0 & 0 & 1 & 1\cr
4 & 1 & 1 & 1 & 1 & 0 & 0 & 1 & 0\cr
5 & 0 & 1 & 0 & 1 & 0 & 1 & 1 & 1\cr
6 & 0 & 0 & 0 & 1 & 0 & 1 & 0 & 1\cr
\hline
\end{tabular}
\end{table}

The subscript ``p'' of ${\cal I}_p$ should symbolize that this construction of an ideal is a ``positive'' construction, i.e. taking the {\em observed transitions} into account, whereas $\cal I$ takes the {\em non-observed transitions} as a construction principle. The advantage of the construction of $\cal I$ is, that adding new transitions to the ``observed ones'' only reduces the elements of $\cal I$ in a ``subset'' manner. The more observations I take into account the less  rules about the process are valid. The advantage of the ideal ${\cal I}_p$ is its simple (positive) way of construction and its connection to $\Phi$ in case of Theorem~\ref{th:1}. All polynomials $\beta\in {\cal I}_p$ which do not include the variable $1'$ evaluate to zero for all observed transitions. Both ideals, thus, represent ``transition rules''. 

Now we replace the last generator $1'+\Phi(1)$ of the ideal ${\cal I}_p$ by $1+\Phi(1)$ and get a new ideal
\begin{eqnarray*}{\cal F}&=&\langle A' + ABD + ABC + BC + AC + C, \cr
&&B' + ABC + ACD + AC + BC + DC + C,\cr
&&C' + ABCD + ABC + BCD + ACD + AC + BC + DC + C, \cr
&&D' + ABC + AC + BC + BD + C, \cr
&&1 + ABC + AC + BC + BD + C \rangle.
\end{eqnarray*}
One can show (in general) that ${\cal I}={\cal F}$ if the conditions of Theorem \ref{th:1} are met.

\begin{theorem} \label{th:3}
If the conditions of Theorems \ref{th:1} and \ref{th:2} hold and an ideal ${\cal F}$ is constructed by the $\Phi$-images of the variables $A,B,C,\ldots$ like above and by $1+\Phi(1)$, then it is identical to $\cal I$ which is given as ideal of all polynomials which select subsets of non-observed $\{0,1\}$-patterns.
\end{theorem}

{\bf Proof:} All generating polynomials of ideal $\cal F$ select subsets of non-observed $\{0,1\}$-patterns. According to the remark in Sec.~\ref{sec:remark2}, we thus get ${\cal F}\subseteq {\cal I}$, because $\cal I$ ``selects'' {\em all} subsets of non-observed patterns. Furthermore, also according to this remark, to show ${\cal F}\supseteq {\cal I}$, we only have to prove that any selecting polynomial $\delta\in{\cal I}$ which selects one special non-observed $\{0,1\}$-pattern is also element of $\cal F$. A given polynomial $\delta=\alpha\beta$ can be represented by a product of a polynomial $\alpha$ which selects the respective starting-point pattern of $\delta$ (expressed by factors of the form $X'$ or $(X'+1)$, like in Tab.~\ref{tab:variety}) and a polynomial $\beta$ which selects the end point pattern (expressed by factors of the form $X$ or $(X+1)$). For the end point pattern we make a case distinction. {\bf Case 1:} The end point pattern is not observed. Thus, $\beta\in {\cal F}$ because of the generator $1+\Phi(1)$ of $\cal F$ which selects the subset of all non-observed end point patterns. Therefore, $\alpha\beta=\delta\in{\cal F}$. {\bf Case 2:} The end point pattern is observed. Due to the conditions of Theorem \ref{th:1}, there is one observed starting point which leads to this end point. This starting point has a selecting polynomial $\gamma$. Due to the replacement of $1'$ by $1$ in the generator of $\cal F$ and due to Theorem \ref{th:2}, the polynomial $\gamma + \widetilde{\beta}\in {\cal F}$ is part of the ideal, where $\widetilde{\beta}$ selects all end points of the ``starting point'' $\Gamma_\gamma$. Thus,
\begin{eqnarray*}
{\cal F}&\ni&(\gamma+\widetilde{\beta})\alpha\beta \cr 
        && = \underbrace{\gamma\alpha}_{=0}\beta + \alpha \underbrace{\beta\widetilde{\beta}}_{=\beta}\cr\cr
        && =\alpha\beta=\delta,
\end{eqnarray*}
where $\gamma\alpha=0$, because the {\em observed} starting point is not in $\Gamma_\alpha$, and $\beta\widetilde{\beta}=\beta$, because the end point selected by $\beta$ is element of the set which is selected by $\widetilde{\beta}$, i.e., because $\Gamma_{\beta}\subseteq\Gamma_{\widetilde{\beta}}$. 
$\Box$

\paragraph{Remark.} In fact, the constructions of the two ideals $\mathcal{I}$ and $\mathcal{I}_p$ follow fundamentally different principles. This becomes particularly evident from the inequality $1' \neq 1$. For the ideal $\mathcal{I}_p$, this inequality expresses that $\Phi(1)$ --the set of all successors-- is in general not the entire state set $S$. In other words, the selecting polynomial is not equal to $1$.
However, if we were to add an additional column labelled ``$1'$'' to Tab.~\ref{tab:varietyD}, assigning the value $1$ to every row (i.e., to every starting point), then the equality $1' = 1$ would hold for the observed transition patterns according to the principles of $\mathcal{I}$. In this setting, the polynomial $1' + 1$ would select a subset of non-observed patterns --namely those patterns that contain a $0$ in the position corresponding to $1'$ in the table. Consequently, $1' + 1 \in \mathcal{I}$.
This illustrates the different semantic roles of $1'$ in the two constructions.

\subsection{Beyond endomorphisms -- ``non-square'' cases}
${\cal K}$ is an endomorphism between vector spaces, whereas $\Phi$ is a self-mapping and in special cases a ring endomorphism.  Using the above method to construct a principal ideal would also allow to use different descriptors for the starting points of transitions and for the end points --like it is the case in our introductory example of patients with acute chest pain (description of starting point) and patients with an immediate ECG and blood sampling (description of the end point), or like adding an ``$1'$''  as variable according to the last remark. Thus, e.g., we could use $A, B$ for the starting points and $B, C, D$ for the end points. The mapping $\Phi$ would turn into ${\Phi}:\mathbb{Z}/2\mathbb{Z}[A,B]\rightarrow \mathbb{Z}/2\mathbb{Z}[B,C,D]$ in this case which is not a self-mapping anymore. The constructed ideal $\cal I$ would consist of the variables $A', B', B, C, D$. Note that in the literature there also exist ``non-square'' approximations of the Koopman operator, particularly in data-driven methods such as EDMD and DMD, where the operator acts between function spaces of different dimensions (\cite{Williams2015, Brunton2016, KordaMezic2018}).

Usually these cases can be embedded into a ``square'' structure. The patient with acute chest pain did not have an ECG before entering the hospital and may still have acute chest pain when the treatment has started. Although we can embed the non-square case into a self-mapping structure, some descriptions of the patient do not play a role at the starting point and some descriptors may be irrelevant at the end point. The construction of the ideal $\cal I$ allows for removing clearly irrelevant descriptors from a table like Tab.~\ref{tab:variety}.  

Also the non-square case allows for the structure of a ring homomorphism (without $\Phi(1)=1$) in certain cases. The definition has to be adjusted:

\begin{definition}
Given rings $R$ and $S$. A mapping ${\Psi}:R\rightarrow S$ is a {\em ring homomorphism} iff (i) ${\Psi}(\alpha\cdot \beta)={\Psi}(\alpha)\cdot {\Psi}(\beta)$ and 
(ii) ${\Psi}(\alpha +  \beta)={\Psi}(\alpha)+ {\Psi}(\beta)$ for all $\alpha,\beta \in R$.
\end{definition}

This provides the following 

\begin{theorem}
If the transition relation ``$\sim$'' is a mapping $m:\Sigma\rightarrow \Pi$ (i.e. the transition relation $\sim\subseteq\Pi\times\Sigma $  is left-unique), then the associated set-based transition function ${\Phi}:\mathbb{Z}/2\mathbb{Z}[{\cal X}]\rightarrow \mathbb{Z}/2\mathbb{Z}[{\cal Y}]$ is a ring homomorphism, where $\cal X$ and $\cal Y$ are non-empty finite sets of Boolean variables. 
\end{theorem}

The proof is identical to Theorem 1. 

\subsection{Unknown entries}

Often observations are case-based, we do not know whether the patient with a broken nose also suffered from acute chest pain, because this descriptor is not available for this patient. Every single observation may be reported in a different way. Thus, we should be able to deal with missing entries in Tab.~\ref{tab:variety}. Here are different approaches to deal with this problem: 
\begin{itemize}
\item[1.] {\em ``These are different processes''}: Different patients may be treated as ``different processes'' in hospital. We can get rid of missing entries in a table like Tab.~\ref{tab:variety} by removing rows. Removing rows would mean that we explicitly remove observations. We classify them as ``not belonging to this process''.  
\item[2.] {\em ``These descriptors are irrelevant''}: Additionally to or instead of deleting rows, we can also remove columns. Removing columns can lead to ``non-square'' cases which does not change the way the ideal $\cal I$ is constructed. The removed descriptors are considered to be irrelevant for the actual process. 
\item[3.] {\em ``No knowledge about the missing descriptors in these cases''}: Imagine, in  the first row of Tab.~\ref{tab:variety} the values of descriptors $B$ and $C$ are missing. Then we would write down the selecting polynomial $A'(B'+1)(C'+1)A$ for this row. The second row would also be selected by this polynomial. In order to make the list of selecting polynomials unique, the second row would have to be discarded. This means, for all missing entries we reduce the selecting polynomial to those descriptors which are known and we remove all (other) rows of the table which are also selected by this reduced polynomial. This procedure would mean that $B$ and $C$ would be treated as arbitrary, if $A'=1, B'=0, C'=0,$ and $A=1$.  
\item[4.] {\em ``Filling the missing entries''}: We could try to fill the missing entries to our best knowledge. In this case we could add another descriptor $D$ to the table which is $D=1$ whenever we manipulated a row of the table. Then those observed transitions are marked which are not ``surely known''. Thus, logical statements which include the level of evidence are generated when computing the ideal $\cal I$.   
\end{itemize}

\subsection{Looking for exceptions}

We are looking for ``exceptional transitions'' now. Not every rare observation should automatically be treated as an exception. Note that every row of Tab.~\ref{tab:variety} is different and, thus, a rare observation. In real-word applications, unusual events possibly highlight the natural variability within a system rather than contradicting its rules. For example, a rare weather pattern or an uncommon behavior in animals may still fit within the broader framework of established principles. 

For the identification of exceptions we will use the Gröbner Basis of $\cal I$. An essential step in computing a Gröbner basis is the choice of suitable generators. The polynomial $\sigma$ is a generator of the ideal $\mathcal{I}$. A Gröbner basis of $\cal I$ can be determined starting with $\sigma$ and using the Buchberger algorithm (\cite{Buchberger1965, CoxLittleOshea2007}). These are the resulting elements of a Gröbner basis of $\cal I$:
\begin{eqnarray*}
&&A' + A + B + 1,\cr
&&BC + B + C + 1,\cr
&&AC + B' + C' + B + C + 1,\cr
&&C'C + C',\cr
&&B'C + B',\cr
&&AB + A,\cr
&&C'B,\cr
&&B'B + C'B + B' + C',\cr
&&C'A,\cr
&&B'A,\cr
&&B'C' + C'.
\end{eqnarray*}
On the one hand, all these elements provide logical statements about the process in Fig.~\ref{fig:Vendogram}. The equation $A' + A + B + 1=0$, for example, means that a process starting in $A$ will end in $A$ and $B$ or it will neither end in $A$ or $B$. Another example: the equation $B'A=0$ means that there is no transition which starts in $B$ and ends in $A$. 
On the other hand, every element of $\cal I$ is a sum of multiples (in terms of multiplication with arbitrary Boolean polynomials) of the elements of the Görbner basis.

The selecting polynomials in Tab.~\ref{tab:variety} are not elements of $\cal I$. Thus, polynomial division applied to the selecting polynomials produces a remainder with regard to the ideal $\cal I$. This remainder can be computed using the Gröbner basis. The remainders are shown in the last column of Tab.~\ref{tab:variety}. 

The meaning of the remainder is, that the according polynomial expression has truth value $1$ only for the given observed transition. For example, take transition No. 2 with remainder $AC$. This transition is the only one with $A=C=1$. If we add remainder No. 1 and remainder No. 6, we arrive at the polynomial expression $C+1$. This means, that No. 1 and No. 6 are the only transitions with $C=0$ (which do not end in $C$).

Since the chosen sets $A,B,C$ in our example do not carry any concrete semantic meaning, it becomes impossible to judge which of the observed transitions should genuinely be considered exceptions. Without a meaningful interpretation of these sets, the distinction between ordinary variability and true anomalies remains unclear, and any classification of exceptions would be arbitrary rather than grounded in the system’s actual structure.

At this point, the semantic content of $A,B,C$ becomes relevant and maybe changes of the meaning of $A,B,C$ (re-coordination) becomes ``useful''.

\subsection{Refining the assignment scheme based on exceptions}

A ``meaningful insight'' from elements of $\cal I$ emerges when system states are coordinated in a suitable way. An initial assignment of observations into sets $A, B, C,\ldots$ can possibly be ``improved'' by refining the criteria that define these sets.  The act of improving the assignment is essentially a re-coordination that brings meaningful logical statements in terms of (new) $A,B,C,\ldots$ into sight, i.e., into $\cal I$.  When feature assignments are changed, the reference system for coordinating observations also shifts. This means that some ``old'' feature assignments may no longer align correctly with the new assignments. Simply speaking: $\{0,1\}$-entries in Table \ref{tab:variety} change. If these changes are restricted to some rows of the table, then the corresponding observations turn into exceptions in terms of the ``old'' coordination. Thus, we try to identify exceptions in Tab.~\ref{tab:variety}. 

Removing exceptions from the table increases the number of elements in the respective ideal, because the number of ``non-observations'' increases. This ``removing'' can be done mathematically by looking at the remainders in Table \ref{tab:variety} and by including (one or more) corresponding remainder polynomials as part of the list of generators of the ideal to get an extended ideal ${\cal I}'\supset {\cal I}$.  

The remainder polynomials in Table \ref{tab:variety} characterize in which way the corresponding observation differs from the other rows. Consider the remainder polynomial $C'+B+1$ in transition No. 3 as an example. This polynomial means that only in transition No. 3 the value of $C'$ is equal to the value of $B$.  Only for transition No. 3 the value of $C'+B+1$ is $1$.  This is not the only specialty of this transition. The remainder polynomials form a class of polynomials which are all remainders with regard to the ideal $\cal I$ -- the remainder class. Any sum of the polynomial $C'+B+1$ with an element of $\cal I$ provides a specialty of transition No. 3. In practice: Take the polynomial $C'+B+1$ and consider the Gröbner basis element $AC+B'+C'+B+C+1\in{\cal I}$. If $C'+B+1$ extends $\cal I$ to the new ideal $\cal I'$, then also the sum of these two expressions is an element of $\cal I'$. Thus, $AC+ B'+ C$ is an element of the new ideal $\cal I'$ and not an element of the ideal $\cal I$. This leads to an equation $B'= C(A + 1) $. This expression means that the set of transitions which start in $B$ is the same like the set of transitions which end in $C$ but not in $A$ for all non-exceptional observations. Thus, for all transitions except for No. 3 the rule $B'=C(A+1)$ is valid. We treat transition No. 3 as an exception, because it violates this rule in the ``old'' coordinate system. 

Assume that $B'=C(A+1)$ is an interesting rule for the analyzed system. The assessment of ``being interesting'', of course, depends on the semantic content of $A, B$ and $C$ and cannot be justified solely by mathematics. 

Note that transition No. 3 is a valid observation and cannot be ignored. Extending the ideal from $\cal I$ to $\cal I'$ does not really solve the problem of taking all observed transitions into account. Instead of extending the ideal $\cal I$, we can ``change it'' by refining the (semantic) meaning of $A, B,$ and $C$ in such a way that only transition No. 3 has to be re-coordinated. How can we do this? We know that $B'+C(A+1)=0$ for all transitions except for No. 3. We will refine $A, B, C$ in such a way that this rule also accounts for No. 3 (and does not change for the other transitions). This could be done, e.g., in either of the following four ways:
\begin{itemize}
\item[1.] Find a description $D$ which only is true for the starting point of transition No. 3 and false for all other points. Then replace feature $B$ by feature $B+D$. This would only change the entry of $B'$ in the third row of Table \ref{tab:variety} leading to validity of $B'=C(A+1)$ for every transition.  
\item[2.] Find a description $D$ which is only true for the end point of transition No. 3 and false for all other points. Then replace feature $A$ by feature $A+D$. This would only change the entry of $A$ in the third row of Table \ref{tab:variety} leading to validity of $B'=C(A+1)$ for every transition.
\item[3.] Find a description $D$ which is only true for the end point of transition No. 3 and false for all other points. Then replace feature $C$ by feature $C+D$. This would only change the entry of $C$ in the third row of Table \ref{tab:variety} leading to validity of $B'=C(A+1)$ for every transition.
\item[4.] Find a description $D$ which is only false for the end point of transition No. 3 and true for all other points. Then replace feature $C$ by feature $CD$. This would only change the entry of $C$ in the third row of Table \ref{tab:variety} leading to validity of $B'=C(A+1)$ for every transition.  
\end{itemize}

By changing entries in Table~\ref{tab:variety}, we in general do not just extend the ideal $\cal I$, but in fact we change it to another ideal $\cal I''$. Now $\cal I''$ is the new starting point of our analysis. We can apply the described method iteratively to further ``improve'' the coordination.
 
\section{An Illustrative Example}\label{sec:casestudy}

The derivation of meaningful logical rules from observed processes does not occur in a single, purely formal step; rather, it unfolds through iterative cycles of interpretation and refinement. Each cycle begins with a set of possible descriptors, which are then confronted with observational data. Only those logical statements that do not contradict the observed transitions survive this filtering process. We represent them by Boolean polynomial ideals.
Checking for relevant elements of these ideals or for relevant exceptional observations (remainder classes) is again not purely a mathematical question. In this sense, knowledge is not extracted mechanically but emerges through repeated interaction between semantic understanding and empirical constraints. Without semantics, the rules remain disconnected from the meaning of the processes they aim to capture.

The purpose of this example is therefore not to promote a purely data-based methodological approach, but to demonstrate how theoretical concepts become operational when descriptors are proposed and tested. 

We will present a biochemical process in Sec.~\ref{sec:4.1} and how the trajectory of observations is constructed in Sec.~\ref{sec:4.2}. Then we will present  two different ways to analyze selected descriptors in Sec.~\ref{sec:m1} and in Sec.~\ref{sec:m2}, respectively. 

\subsection{Biochemical background of the given observation data}\label{sec:4.1}
\begin{figure}[htb]
\centering
\includegraphics[width=0.45\textwidth]{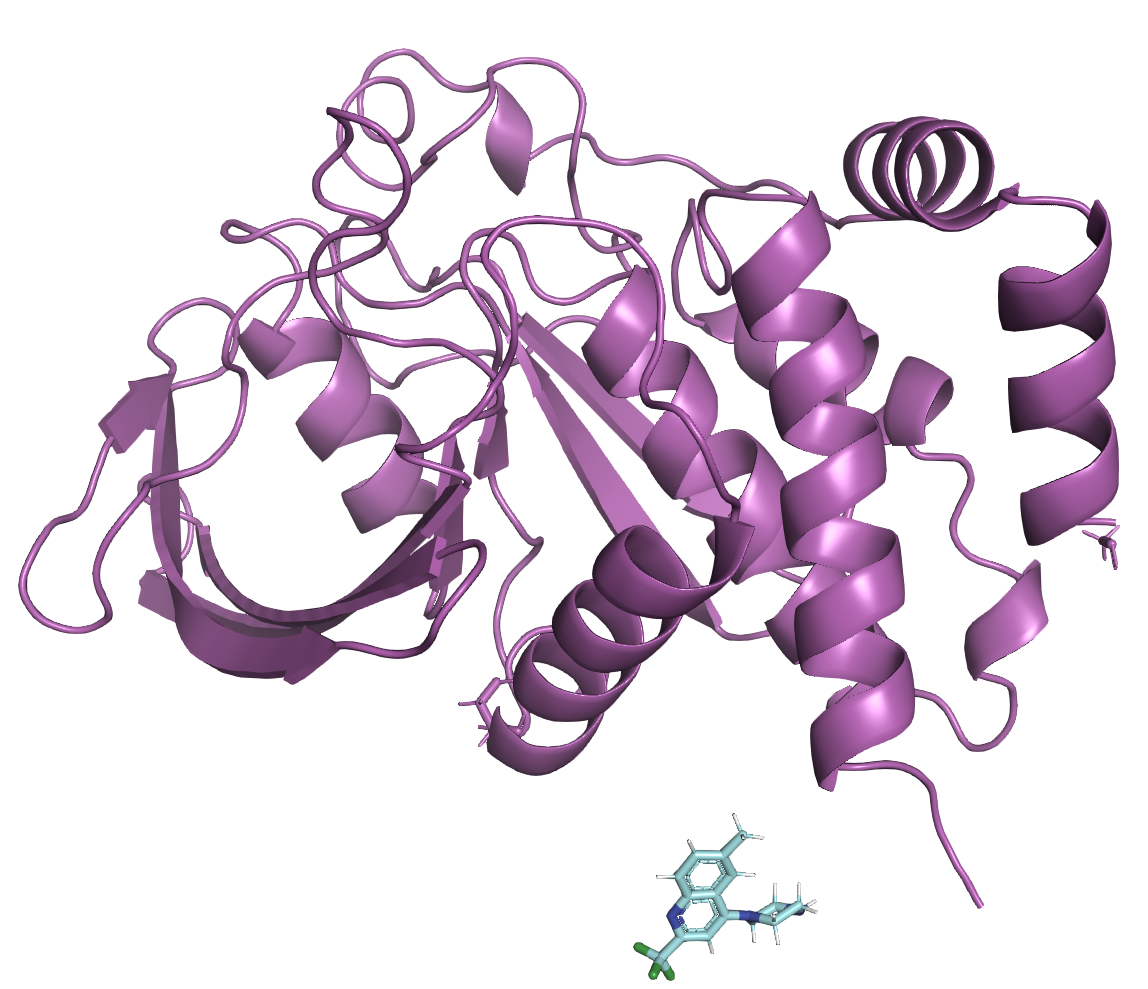}
\includegraphics[width=0.45\textwidth]{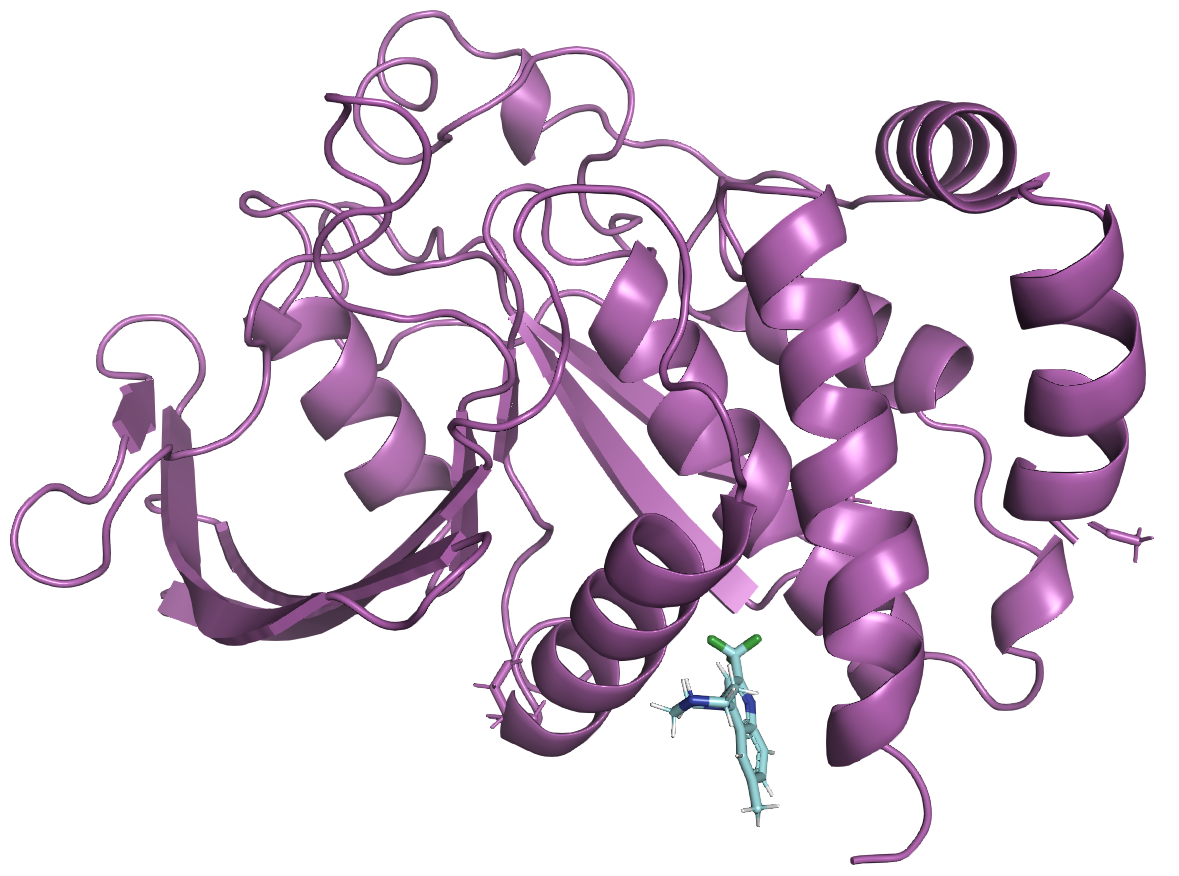}
\caption{\label{fig:simulation} A molecular dynamics simulation started with the left microscopic conformation of the protein (PTP1B, with ligand KB8) and ended with the right microscopic conformation. How to describe what is happening in this simulation from a structural point of view? Binding of the ligand is one part of the process, but also structural changes inside the protein are important.}
\end{figure}
\begin{figure}[htb]
\centering
\includegraphics[width=\textwidth]{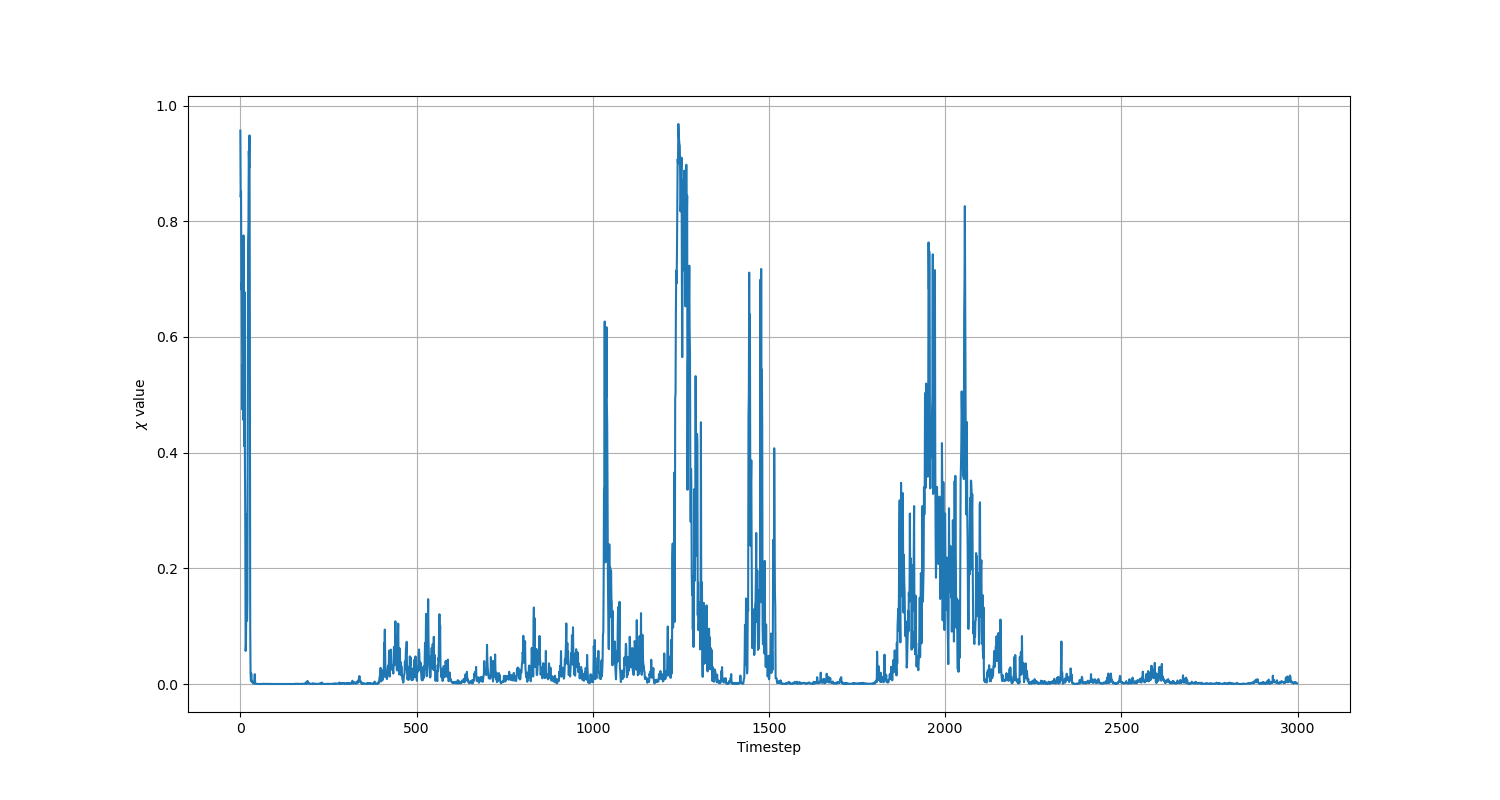}
\caption{\label{fig:chi} The $\chi$-value computed via ISOKANN based on the simulated trajectory is in between $0$ and $1$ for every step. It sorts all points of the trajectory from the ``starting point of the rarest process'' (lowest $\chi$-value) to the ``end point of the rarest process'' (highest $\chi$-value). From this plot it does not become clear where the ``logically'' interesting transitions of the process are to be found.}
\end{figure}
Protein Tyrosine Phosphatase 1B (PTP1B) is an intercellular enzyme in humans and is well studied for diabetes, obesity, and metabolic diseases. It removes phosphate groups from tyrosine amino acids on its target proteins. 
PTP1B has a catalytic site that recognizes phosphorylated tyrosine from its substrate/target protein.  The neighboring WPD loop (made up of specific amino acids Trp-Pro-Asp) moves in and out during catalysis, helping transfer protons during the reaction. The conformational changes in PTP1B can be modulated by ligand binding, inhibiting its function (\cite{delibegovic2024ptp1b}). There are several binding sites reported for PTP1B. This means, there are more than one possible way to modulate PTP1B. In this study, we analyze a molecular dynamics trajectory of a reported ligand (KB8) that binds the PTP1B to a site during simulation and its effect on it.  
We generated a time series trajectory using OpenMM (\cite{openmm}) modeling the ligand and protein solvated in water in a box. 



\paragraph{More detailed.} The protein-ligand complex was solvated by using the TIP3P-FB force field with a padding distance of 1.0 nm and an ionic strength of 0.15 molar, consequently yielding a simulation box of 15212 water molecules. To sample from the canonical distribution (NVT ensemble), Langevin leapfrog integrator with friction coefficient $\gamma=1.0 \: \text{ps}^{-1}$ and timestep $\Delta t$ = 2.0 fs was used. Hydrogen bonds were constrained by the SHAKE and RATTLE algorithms, and all non-bonded interactions were approximated by the Particle Mesh Ewald (PME) method. The system was equilibrated for 20 ps before production runs at the temperature of $T = 310.15 \pm 5\: K$. After equilibration, a trajectory of 100 ns with $5 \times 10^7$ steps were generated, out of which $10^4$ samples were extracted, with a step size of 10 ps. From this trajectory we analyze an interval of 3000 frames.

\subsection{Generating transition ``arrows'' in full-dimensional space}\label{sec:4.2}
At the beginning of our analysis, we must select an initial set of possible descriptors in order to
initiate the iterative cycle of knowledge gain. In the analysis of MD simulations, parameters such as
the root mean square deviation (RMSD) and the root mean square fluctuation (RMSF) are commonly
used to characterize the long-timescale behavior of proteins. While informative, these metrics alone are not sufficient to fully capture the underlying dynamics. Rare, functionally important conformational transitions are often obscured by rapid, short-timescale fluctuations. for example, sidechain rotamer flips, loop flickering, dominate in standard observables. Comparing the initial and final simulation step of the trajectory is similarly inadequate as it ignores the dynamical pathways connectiong them, see Fig.~\ref{fig:simulation}. Resolving these subtle, slow, rare transitions requires analysis of the full trajectory in a way that it separates timescales. The Koopman operator based $\chi$-function (according to Sec.~\ref{sec:endo}) provides a principled way to achieve a ``reaction coordinade'' by iteratively approximating dominant eigenfunctions of the process. The analysis of $\chi$ suppresses the fast noisy fluctutations and emphasizes the slow kinetic modes of the system. This makes it possible to isolate rare but functionally essential conformational transitions that shape functional landscape of the protein. 
Among several available trajectories and several possible
constructions of a $\chi$-function, we deliberately selected one data set and one specific $\chi$-function
that, in our view, contain structural information from which meaningful logical rules may be extracted.
This choice is not unique, but it provides a concrete starting point for the subsequent refinement cycle.

Why selecting a $\chi$-function? Reversibility of the dynamical model implies that any transition observed along the trajectory may also
occur in the opposite direction, so the temporal order of frames alone does not reveal whether a given
segment of the trajectory corresponds to progress toward the reaction or regression away from it. To
reduce this ambiguity, we rely on the selected $\chi$-function, which provides a scalar ordering of states
along a reversible trajectory. The $\chi$-function assigns to each simulation step (frame) a value that
increases monotonically along the reaction direction, allowing us to determine for any pair of consecutive
frames whether the simulation locally moves forward or backward along the reaction coordinate. The
calculated $\chi$-values along the 3000 steps of the trajectory are shown in Fig.~\ref{fig:chi}.


\paragraph{More detailed.} The $\chi$-function was computed with a multi-layer perceptron (FeedForward Neural Network) programmed in PyTorch, using ISOKANN by ~\cite{rabben2020isokann}, by \cite{SikorskiRiberaBorrellWeber2024}, and the implementation of \cite{donati2025}. To find the minimum of the loss function, stochastic gradient descent with the Nesterov momentum was used. Hyperparameters -- the number of nodes in the hidden layers, activation function, learning rate, L2 regularization coefficient, batch size of input features, and the number of training epochs for a power iteration -- were tuned with bayesian optimization method.

\subsection{Method 1: Beyond Koopman}\label{sec:m1}
The first way to analyze the data is according to the construction of ideals like shown in Sec.~\ref{sec:BeKo}.

\subsubsection{Choice of the Boolean descriptors}
Usually, the initial selection of descriptors relies heavily on expert bias: researchers choose structural
or geometric quantities that, based on their intuition, appear relevant for describing the process. In our
case, however, we have access to the $\chi$-function values along the trajectory, which allows us to guide
and bias this initial selection in a more systematic manner. Instead of relying solely on intuition, we use
the $\chi$-values to evaluate which structural features report most strongly on the progression along the
reaction coordinate.

The Boolean descriptors are based on the structure of the protein backbone and on the position of the ligand. This is visualized in
Fig.~\ref{fig:simulation}. In the backbone, we focus on special carbon atoms (the C$\alpha$
atoms, i.e., 284 discrete points on the backbone), which provide a coarse but informative representation of the
protein conformation. For the ligand position (the ligand is named KB8), we also take the ligand's carbon
atoms into account. For every pair of C$\alpha$ atoms in the protein backbone, and for every pair consisting of a
protein C$\alpha$ atom and a carbon atom of the ligand, we compute the mutual information between
their inter-atomic distance and the $\chi$-function. This quantifies how strongly each distance
reports on the progression along the reaction. Based on this ranking, we select the six distances with the highest mutual
information as descriptors $A$ till $F$, see Tab.~\ref{tab:distances}.

\begin{table}[h]
\caption{\label{tab:distances} All inter-atomic distances for which the mutual information with $\chi$ is higher than $0.474$. Interestingly, all these distances are between the protein and the ligand. Protein-protein inter-atomic distances have a maximal mutual information value of $0.265$. The numbers of the C$\alpha$ atoms correspond to the numbers of the amino acids (residues) of PTP1B. The number of the carbon atoms (of the KB8 ligand) are taken from the output file of the simulation. }
\centering
\begin{tabular}{|c||c|c|c|c|}
\hline
Variable & C$\alpha$, res. No. & KB8, atom No.& mutual information & mean distance [\r{A}]\cr 
\hline 					
A, A'& TYR 124  & C-4617 & 0.5027 &30.1949\cr
B, B'& ALA 122 &  C-4607& 0.4799 &31.8307\cr
C, C'& TYR 124&  C-4607 & 0.4780 &31.5448\cr
D, D'& PRO 126 & C-4607& 0.4777& 29.5187\cr
E, E'& TYR 124 &  C-4606 & 0.4764  &32.1443\cr
F, F'& CYS 92 &   C-4617 & 0.4761 &31.9131\cr
\hline
\end{tabular}
\end{table}

We construct a Boolean representation of the trajectory using a finite set of distance-based descriptors. For each selected atom pair $(i,j)$ let $d_{ij}(t)$ denote the distance between the corresponding atoms at frame $t$. The associated Boolean descriptor $X$ is defined using a threshold $\theta$ as
\[
X(t)=
\begin{cases}
1, & \text{if } d_{ij}(t)<\theta,\\
0, & \text{otherwise}.
\end{cases}
\]
An inter-atomic distance below the mean distance corresponds to ``near'' and we will set Boolean value $1$ for the corresponding variable. A high inter-atomic distance is regarded as ``not near'' and the value of the respective variable will be $0$. In our example,  a table like Tab.~\ref{tab:variety} on page \pageref{tab:variety} comprises of 12 columns $A',\ldots,F'$ (the starting points)  and $A,\ldots,F$ (the end points). A transition in the given trajectory including 3000 consecutive simulation steps leads to an entry in this table only if the $\chi$-value increases from the starting point to the end point of this step. This leads to $1495$ reported transitions.  Only taking unique rows of this table into account leads to $91$ different transition patterns in Table~\ref{tab:uniqu-trans} (see Appendix~\ref{app:unique}).

Most transitions go from ``all variables are zero'' to ``all variables are zero'' (673 out of 1495) or from ``all variables are one'' to ``all variables are one'' (639 out of 1495). Therefore,  the situation ``all variables are one'' (ligand in bound state) versus ``all variables are zero'' (ligand in ``unbound'' state) can be seen as the two macroscopic conformational states of the system, because there are a lot of transitions within these macroscopic states and rare transitions between them. The remaining 183 transitions have 89 different patterns. Many of these patters occur only once. They are rare, but are they exceptional?

\subsubsection{Analysis of the data}\label{sec:analysis1}
\begin{figure}[htb]
\centering
\includegraphics[width=0.25\textwidth]{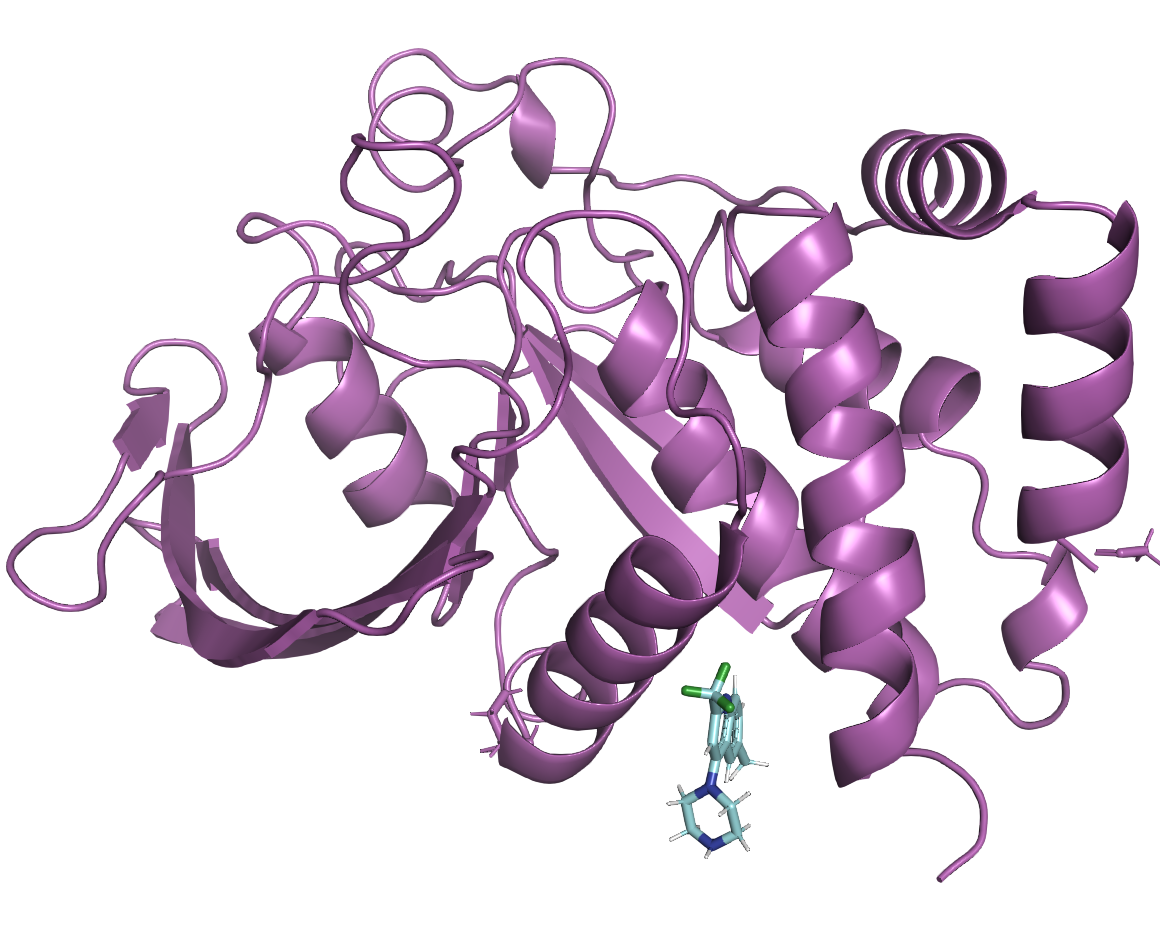}
\includegraphics[width=0.25\textwidth]{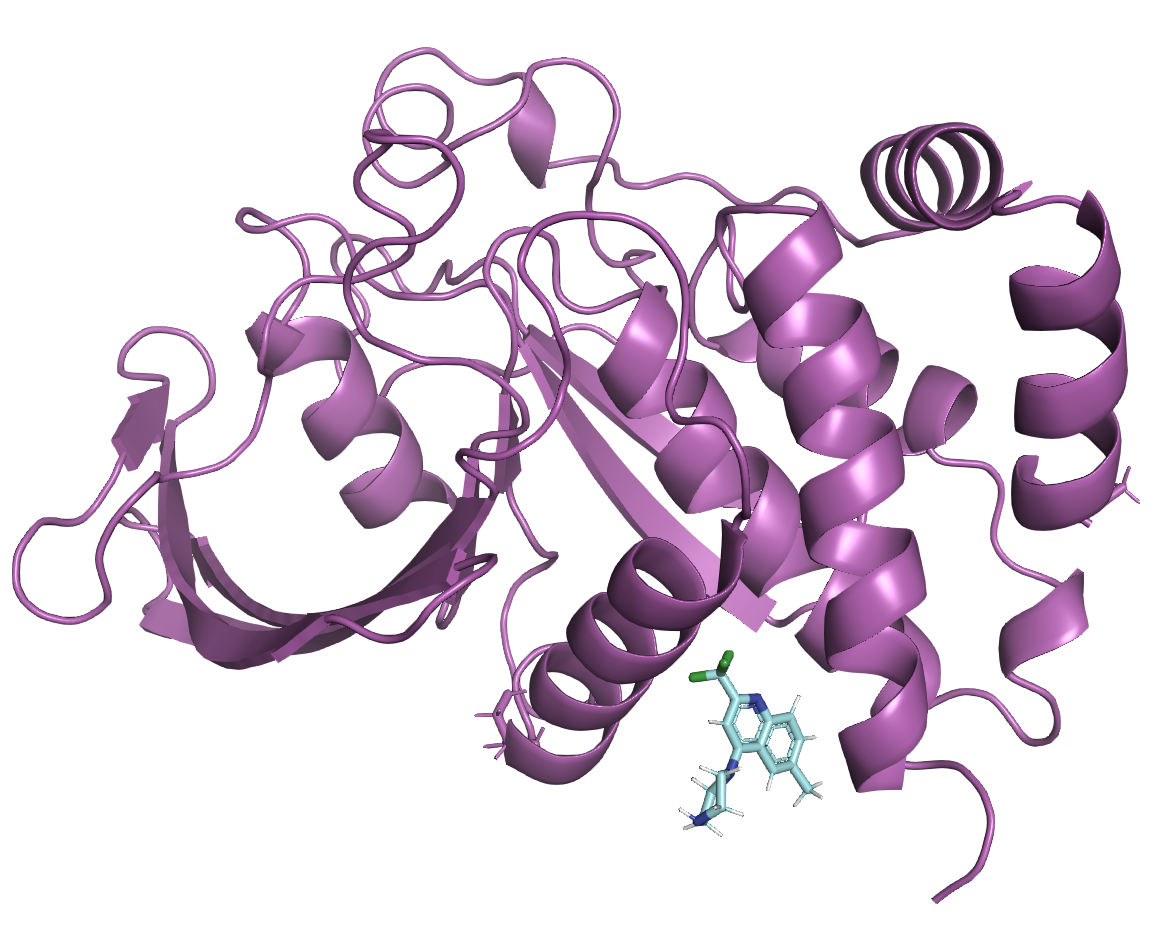}
\includegraphics[width=0.25\textwidth]{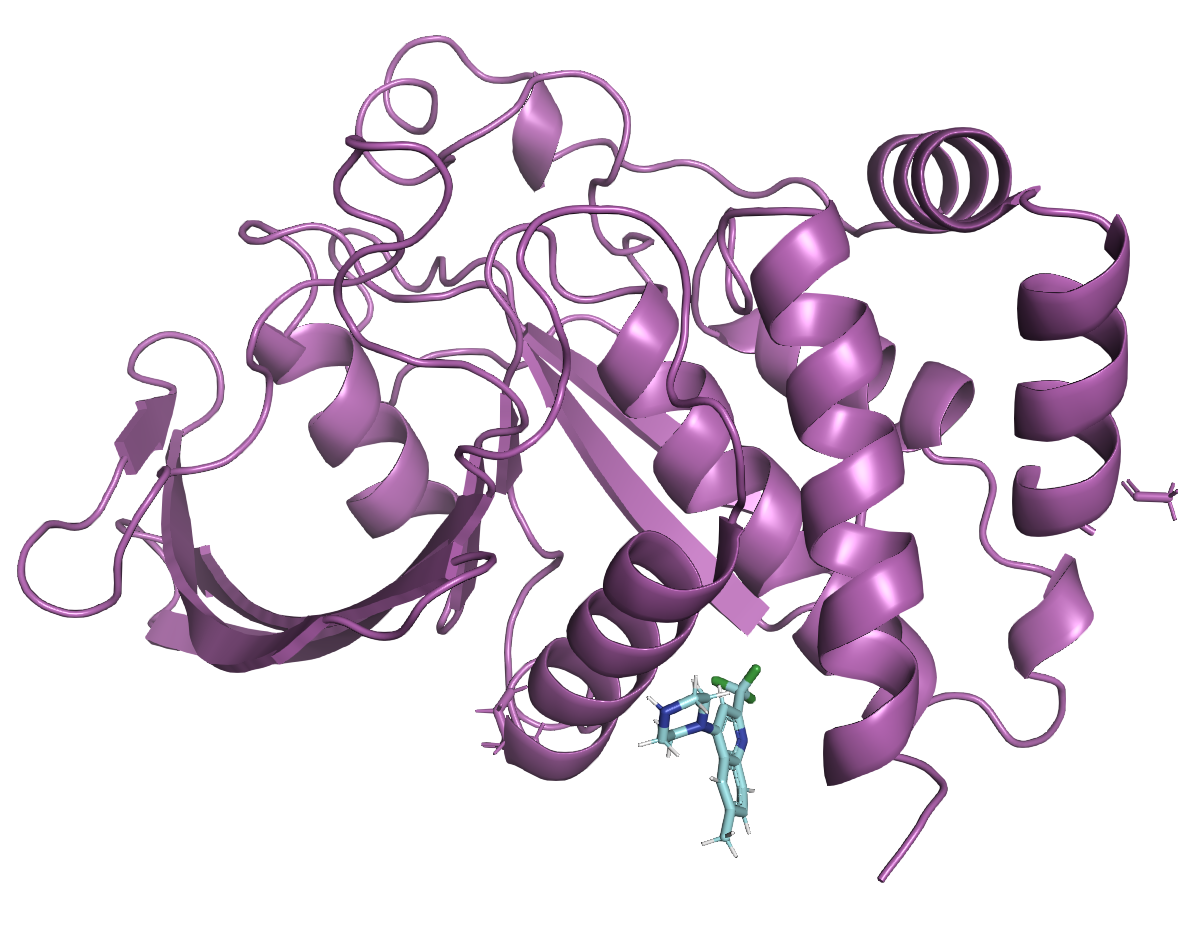}
\includegraphics[width=0.25\textwidth]{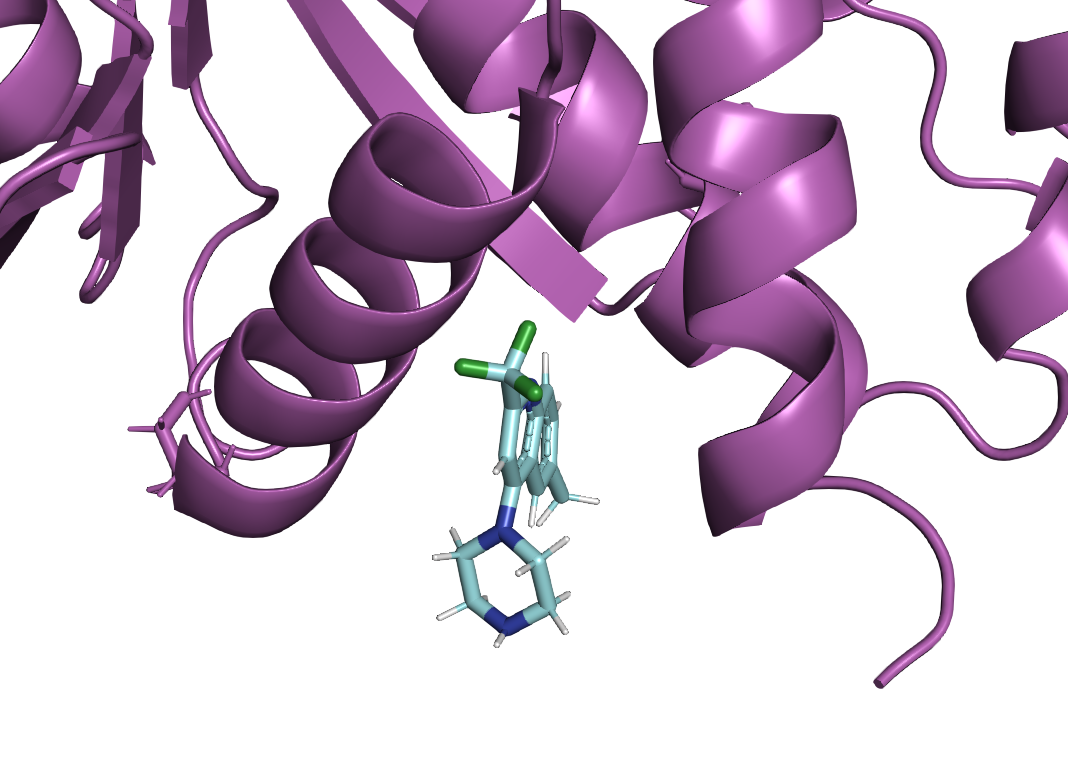}
\includegraphics[width=0.25\textwidth]{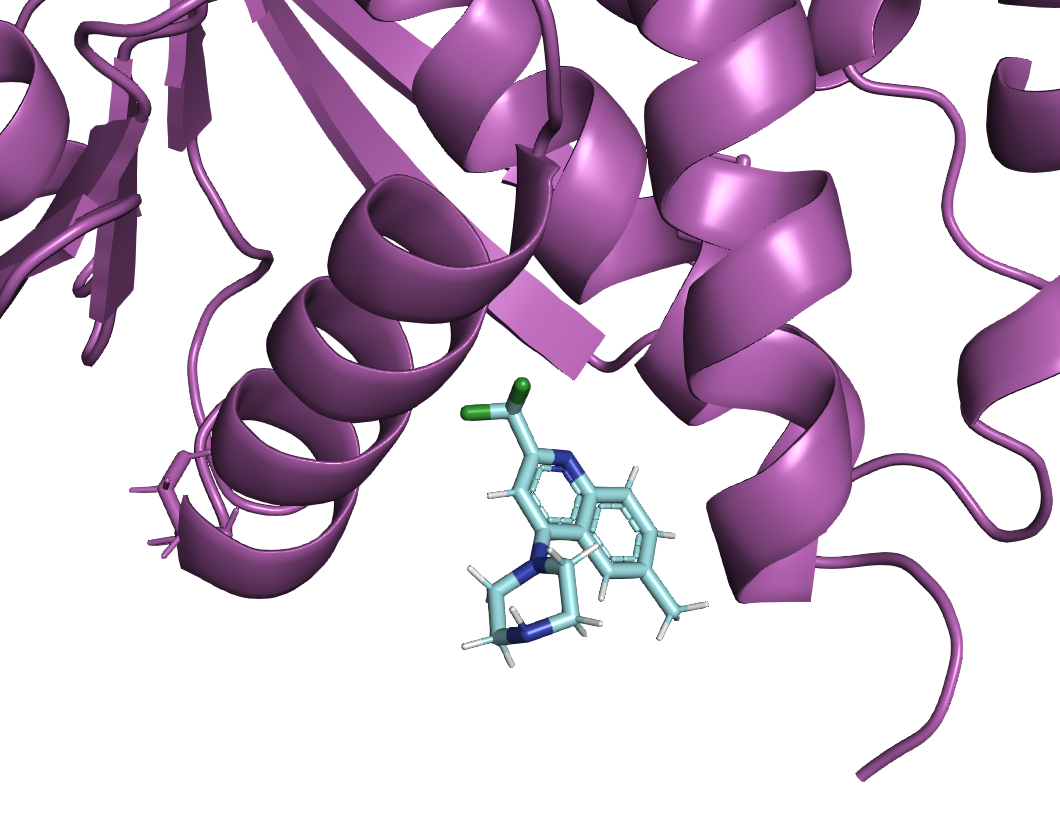}
\includegraphics[width=0.25\textwidth]{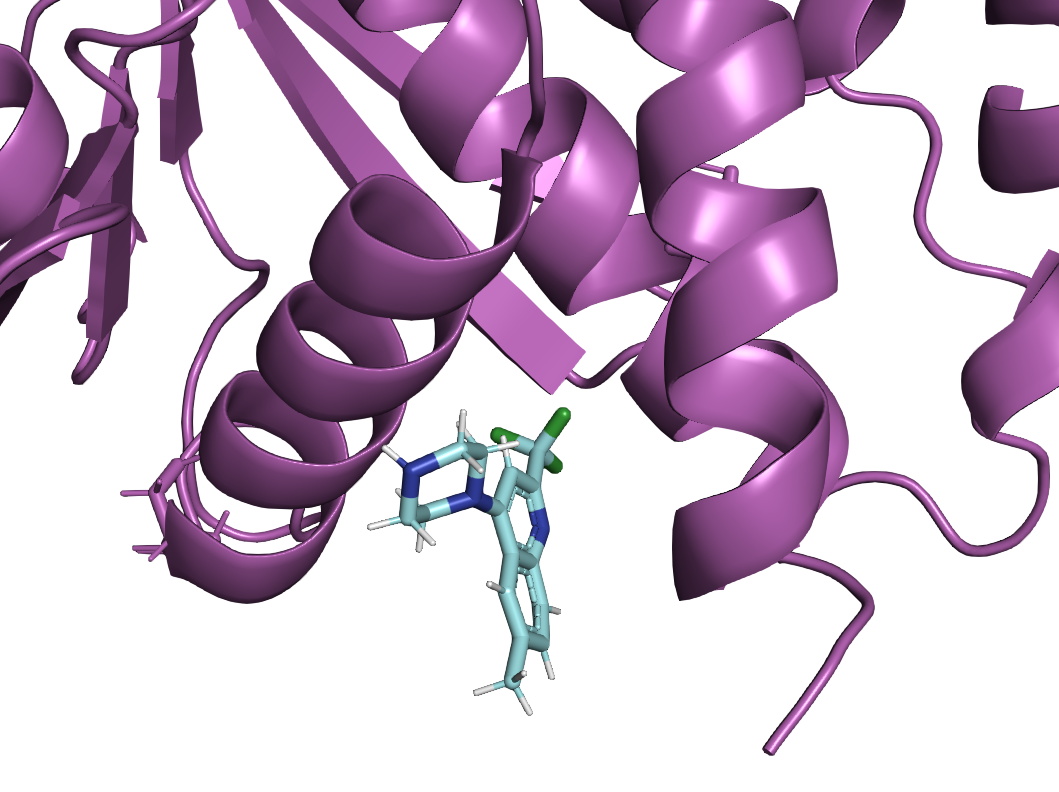}
\caption{\label{fig:stepM1} Deeper analyzing the simulated MD trajectory. Left to right: microscopic state of the trajectory before, at, and after step No. 1514. One could use this exceptional part of the trajectory for further refining the descriptors of the process. }
\end{figure}
Having selected a set of initial descriptors of the process, the next step is to understand which logical
rules can be formulated with them. In particular, we ask: which Boolean statements about these
descriptors are compatible with the observed transitions, and which ones are ruled out by the data?
Table~\ref{tab:uniqu-trans} in Appendix~\ref{app:unique} lists all unique transitions extracted from the trajectory and therefore
specifies the empirical constraints that any admissible logical rule must satisfy.

From these constraints, we derive the full set of Boolean relations that do not contradict the observations.
In Table~\ref{tab:gröbner-app} (see Appendix~\ref{app:Groebner}), we present the constructed Gröbner basis, which generates the Boolean
polynomial ideal $\cal I$ containing all subsets of transitions that are not observed. This ideal characterizes
precisely the logical rules that remain valid under the empirical data and thus forms the algebraic
foundation for the rule extraction step.

Many possible logical rules can be extracted from this basis. However, the ``relevance'' of a rule is not
determined by statistical criteria alone. Even if a Boolean relation is fully compatible with the observed
transitions, its scientific value also depends on its semantic relevance, that is, on whether the rule
captures a meaningful aspect of the underlying biochemical process. In other words, admissible rules form
a large algebraic space, but only a subset of them contributes to genuine understanding of the system.

This ideal $\cal I$ characterizes the full set of logically admissible rules, from which semantically meaningful
rules must then be identified. For example, polynomial No. 10 in Table~\ref{tab:gröbner-app} provides  $(D'+F')(F+1)E=0$. A transition which {\em either} starts in ``near''-configuration of PRO 126 and C-4607  ($D'=1$) or in ``near''-configuration of CYS 92 and C-4617 ($F'=1$) will end in a ``not near''-configuration of TYR 124 and C-4606  ($E=0$) and/or it will end in a ``near''-configuration of CYS 92 and C-4617 ($F=1$). Due to the polynomials No. 11-13, we can formulate the same rule by just replacing the pair of starting descriptors $(D',F')$ with the pairs $(C',D')$, $(B',C')$, or $(A',D')$. All these rules show a strong correlation of the starting points with the end points $E$ and $F$. For a better understanding of the meaning of the equality $(D'+F')(F+1)E=0$ we refer to Table~\ref{tab:observed} (see Appendix~\ref{app:observed}). 

Long Boolean polynomials typically encode a full configurational situation of the system states: they list many variables and clauses because they mirror the combinatorial richness of the observed system, capturing every detail that has not yet been abstracted away. In contrast, short Boolean polynomials with only a few variables act as compressed logical insights. When a polynomial remains valid even after eliminating most variables, it expresses a structural rule that holds across many situations. Such concise expressions often reveal the core logical dependencies of the process rather than its surface‑level complexity. This is also the basic idea of feature selection. Many polynomials of the Gröbner basis are ``long'', but three polynomials (38,76,108) are the sum of only two monomials. They directly lead to the following equations which emphasize the role of the end point descriptors $D, E, F$: 
\begin{itemize}
\item $B'C'F=C'F$: starting with near $C'=1$ and ending in near $F=1$  means that the transition started with a near $B'=1$,
\item $B'C'D=C'D$: starting with a near $C'=1$ and ending with a near $D=1$ means that the transition started with a near $B'=1$, 
\item $A'D'E=B'D'E$: if a transition starts with a near $D'=1$ and ends with a near $E=1$, then the values of $A'$ and $B'$ at the starting point coincide.
\end{itemize}
One can see that these statements are ``beyond Koopman'' since they mix information of the starting points and of the end points, such that a rule like $\Phi(\alpha)=\beta$ can not be constructed. Also, $B'C'=\Phi(B)\Phi(C)$ is not necessarily equal to $\Phi(BC)=(BC)'$, because $\Phi$ is not a ring homomorphism in our Method 1. 

So far, the descriptors $D,E,$ and $F$ seem to be logically interesting. Polynomial No. 7 of the Gröbner basis provides $E(DF+D+F+1)=0$ which directly correlates the ``important'' variables:  a transition ending in a ``near''-configuration of TYR 124 and C-4606  ($E=1$) also ends in a ``near''- configuration of PRO 126 and C-4607 and/or in a ``near''- configuration of CYS 92 and C-4617 ($D=1$ or $F=1$). More simple: a transition arrow which points to the configuration $D=F=0$ and $E=1$ does not exist. This can also be seen in Appendix~\ref{app:unique}. However, there are transitions in the molecular system, which {\em start} from $D'=F'=0$ and $E'=1$. This is a logical exception. Looking at the rows 20 and 21 of the Table~\ref{tab:uniqu-trans} (Appendix~\ref{app:unique}) reveals that this starting conformation (only TYR 124 and C-4606 are in ``near'' configuration) leads to two possible future states: either all inter-atomic distances are in ``near'' (row 21) or all inter-atomic distances are in ``not-near'' configuration (row 20) after this starting point. This means this transition ends in either of the two macroscopic conformational states (``all near'' vs ``all not near''). The logical analysis of these transitions is: their starting point ($D'=F'=0, E'=1$) is not the end point of any $\chi$-forward step. Thus, the starting point is a microscopic source state between the two macroscopic conformational states of the system. Since both transitions (to the ``all near'' and to the ``all not near'' situation) are $\chi$-forward with regard to this microscopic state, it is not a transition state of the process. This is typical for a high-energy state, where a system turns high potential energy into kinetic energy for a major conformational change. Therefore, these are exceptional transitions. Especially row No. 21 shows the initiation of a complete switch of variables. This ($\chi$-forward) pattern only occurs once in the initial trajectory of 3000 steps, namely, in step No. $1514 \rightarrow$ No. $1515$.

Although the learning of the $\chi$-function was based on all inter-atomic distances between
C$\alpha$ atoms of the protein and on distances between the protein and the ligand, the highest
mutual-information values clearly highlight the ligand-binding region. This observation shifts our
focus toward the vicinity of the ligand. The logical analysis of the selected descriptors then points
to a specific segment of the trajectory where a major conformational change is initiated. As explained before, we can refine our understanding of the process by examining an exceptional part of the trajectory.

\subsubsection{Possible biochemical interpretation}

The analysis highlights frame 1514, which serves as a reference point for a closer inspection of the entire trajectory, including the events immediately before and after this frame. Prior to step 1514, the ligand resides in the macroscopic “bound” state. It forms specific contacts with neighboring amino acids via $\pi$-$\pi$ stacking, which keeps the ligand in a parallel orientation relative to the interacting protein residues, with its fluorine atoms pointing outward. This pose is shown on the left in Fig.~\ref{fig:stepM1}.
At step 1514, the ligand adopts a perpendicular orientation with respect to these amino acids, and the critical $\pi$-$\pi$ stacking contacts are disrupted, as illustrated in the center of Fig.~\ref{fig:stepM1}. This microscopic state is associated with a higher potential energy, like it was assumed by logical analysis. The excess energy enables the ligand either to leave the binding pocket or to reorient. In the simulated trajectory, the system has enough energy such that the ligand undergoes a flip transition and rebinds in an alternative pose, shown on the right in Fig.~\ref{fig:stepM1}, where the fluorine atoms now point inward, which is the ``final'' binding pose.

\subsection{Method 2: Turning $\Phi$ into a ring homomorphism}\label{sec:m2}
The previous analysis of the trajectory is rather ``local''. By construction, the Boolean variables
encode inter-atomic distances that often capture similar structural information, as reflected by
their comparable mutual-information values. A more global perspective is obtained through the
construction of the endomorphism $\Phi$ introduced in Sec.~\ref{sec:endo}. Here, the analysis is
not restricted to the ligand region alone.

\subsubsection{Choice of the Boolean descriptors}

In this Method~2, we aim to identify a reduced set of descriptors that induces a state space $S$
in which each successor state has exactly one predecessor, while still allowing for branching into
multiple future states. This structure is required to apply Theorem~\ref{th:1} on
page~\pageref{th:1}. For this purpose, we consider only the $1495$ forward steps in
$\chi$-direction of the trajectory, as constructed in Secs.~\ref{sec:4.1} and~\ref{sec:4.2}.

Since the full set of available descriptors (all pairwise distances between C$\alpha$ atoms of the
protein) is assumed to render the underlying dynamics Markovian, our aim is to extract a small
subset of descriptors that preserves the Markov property at the level of $S$, yielding the
directed-tree structures shown in Fig.~\ref{fig:tree} on page~\pageref{fig:tree}. This reduction aligns with ideas from computational mechanics in the sense that both seek minimal
representations. There, predictive states are constructed by grouping past configurations with
identical future distributions, leading to the $\epsilon$-machines of~\cite{CrutchfieldYoung1989}
and~\cite{ShaliziCrutchfield2001}. While we do not construct such predictive-state partitions, the
analogy lies in eliminating redundant information: the retained descriptors determine how past
configurations are distinguished in the reduced representation. Minimality here ensures that no descriptor is kept unless it is required to preserve the Markovian
transition structure on $S$. Any descriptor whose removal leaves the transition behaviour unchanged
is redundant. In this sense, the logic parallels $\epsilon$-machines: both aim for the smallest
representation that still captures the relevant dynamical distinctions. The resulting directed-tree
structure thus reflects the minimal descriptor-induced distinctions needed to maintain Markovianity
on $S$.

Unlike statistical feature-selection approaches, our selection is guided by preserving the logical
(tree-like) structure of a Markov process. Using a multi-start greedy optimization strategy, we
identified a minimal set of $16$ descriptors with corresponding threshold distances. These enable an
analysis of $\Phi$ as an endomorphism and are listed in Tab.~\ref{tab:descend}. Note that the listed thresholds also have been chosen by the optimization strategy, which means that we selected the features from a theoretically infinite set of possible ones. 

\begin{table}[h]
\caption{\label{tab:descend} With these $16$ descriptors a set of states $S$ is provided in which each successor state has exactly one predecessor but may branch into multiple future states in order to apply Theorem \ref{th:1}. The indices of the C$\alpha$ atoms correspond to the indices of the amino acids (residues) of PTP1B. }
\centering
\begin{tabular}{|c||c|c|c|}
\hline
Variable & C$\alpha$, res. No. 1 & C$\alpha$, res. No. 2& threshold distance [\r{A}]\cr 
\hline 
A, A'& 225 & 259 & $9.0724$ \cr
B, B'& 146 & 170 & $11.4661$ \cr
C, C'& 38 & 64 &  $6.7794$\cr
D, D'& 80 & 166&  $21.7097$ \cr
E, E'& 186 & 226 & $10.6881$\cr
F, F'& 103 & 182  &  $27.7778$\cr
G, G'& 241& 252& $20.0959$ \cr
H, H'& 49 & 61 &   $19.1957$\cr
I, I'& 133 & 258 &  $30.8885$\cr
J, J'& 66& 142 &   $25.5461$ \cr
K, K'& 235 & 238 &  $8.8022$\cr
L, L'& 91 & 125 &   $16.1348$ \cr
M, M'& 229 & 230& $3.8599$ \cr
N, N'& 233 & 234 & $3.8648$ \cr
O, O'& 17 & 225 & $16.9635$ \cr
P, P'& 5 & 278 & $18.70243$ \cr
\hline
\end{tabular}
\end{table}

\begin{table}[h]
\caption{Literature support for structural or dynamical relevance of the listed residue pairs.}
\label{tab:literature}
\centering {\scriptsize
\begin{tabular}{|c|c|c|c|}
\hline
Variable & Region(s) involved & Mechanistic relevance & Literature \\
\hline
A, A' & $\alpha7$ helix & allosteric control of WPD loop  & \cite{choy2017} \\ 
B, B' & central loops &  &  \\ 
C, C' & N-terminal loops & flexible allosteric propagation   & \cite{woods2024} \\
D, D' & loop 11 $\leftrightarrow$ core & distal modulation of catalysis & \cite{choy2017} \\
E, E' & $\alpha6$/$\alpha7$ region & C-terminal allostery & \cite{choy2017} \\
F, F' & catalytic core $\leftrightarrow$ distal loops & binding shifts active population & \cite{hardie2023} \\
G, G' & $\alpha7$ helix & active site and inhibitor sensitive region & \cite{choy2017} \\
H, H' & N-terminal loops & highly dynamic region & \cite{woods2024} \\
I, I' & loop 11 $\leftrightarrow$ C-terminus & long-range allostery & \cite{choy2017} \\
J, J' & N-terminal $\leftrightarrow$ central loops & broader allosteric network & \cite{woods2024} \\
K, K' & $\alpha7$ helix & allosteric hotspot & \cite{choy2017} \\
L, L' & central loops & apo state and inhibitor induced dynamics & \cite{woods2024} \\
M, M' & $\alpha7$ helix & WPD loop based ordering & \cite{choy2017} \\
N, N' & C-terminus & allosteric effects on WPD loop & \cite{choy2017} \\
O, O' & N-term $\leftrightarrow$ $\alpha7$ & & \\
P, P' & N-term $\leftrightarrow$ C-term& &\\
\hline
\end{tabular}
}

\end{table}

Protein tyrosine phosphatase 1B (PTP1B) exhibits a highly distributed allosteric network in which distant structural elements communicate through long-range conformational coupling. Numerous experimental and computational studies have demonstrated that motions of the WPD loop, the $\alpha7$ helix, and several peripheral loops are dynamically correlated over distances exceeding 20--35~\r{A} (\cite{choy2017,hardie2023,woods2024}). Such findings support the use of inter-residue C$\alpha$ distances as mechanistically interpretable descriptors for monitoring allosteric transitions.
Table~\ref{tab:descend} lists the C$\alpha$-C$\alpha$ distance pairs identified as minimal set of Markov structure preserving descriptors. It is interesting to see, whether these descriptors can be used to identify conformational changes of the protein which have been reported elsewhere. 

\subsubsection{Analysis of the data}
Many of the found pairs connect regions previously implicated in allosteric control: for example, residues 225--259 and 241--252 lie within the C-terminal $\alpha7$-helix region, known to modulate WPD-loop closure (\cite{choy2017}); pairs such as 133--258 or 80--166 bridge central loops involved in long-range coupling (\cite{hardie2023}, \cite{choy2017}); and N-terminal pairs such as 38--64 or 49--61 correspond to flexible segments that are not easily predicted as flexible by crystal structures (\cite{woods2024}). To highlight these connections, Table~\ref{tab:literature} maps distance pairs to specific literature that discusses its structural or dynamical relevance. Three of the distance pairs are not readily interpretable from the available literature, and their detailed interpretation will be outside the scope of this article. These references demonstrate that the identified C$\alpha$-C$\alpha$ distances are consistent with experimentally validated allosteric pathways in PTP1B. In the process of selecting a minimal yet dynamically sufficient descriptor set that still preserves the Markovianity required by Theorem~\ref{th:1}, we identified 16 inter-residue C$\alpha$ distance pairs that capture functionally relevant conformational features of the protein. 

Since Theorem \ref{th:1} applies for the descriptors in Table \ref{tab:descend}, the following construction is possible: let the transition map $\Phi$ provide for each descriptor $X$ the Boolean polynomial $\Phi(X)$ which characterizes the set of end states that are successors of the respective starting states (i.e., starting where $X$ is true). We can collect these relations into the ideal
\[\mathcal{I}_p = \langle A' + \Phi(A), \dots, P' + \Phi(P),1' + \Phi(1)  \rangle.\] 
This ideal ${\cal I}_p$ generated by the images of the features $A,B,C,\ldots$ (and by $1$) with regard to $\Phi$ is the algebraic structure which provides all constructable statements of the form ``$\Phi(\alpha)$ are the possible outcomes in conditions $\alpha$'' in the case of the selected descriptors.   

Unfortunately, the images of monomials are extremely large (their normal forms are large). For example, $\Phi(A)$ comprises of several hundreds of monomials. Using these expressions for identifying simple rules is almost impossible. 

Constructing a Gröbner basis for 32 variables (primed and unprimed) for a transition table --like it is done from Table~\ref{tab:uniqu-trans} (Appendix~\ref{app:unique}) to Table~\ref{tab:gröbner-app} (Appendix~\ref{app:Groebner}) -- is also not easy to handle. 

In our analysis we, thus, restrict attention to Boolean polynomials that involve at most three distinct variables, thereby isolating the simplest non‑trivial logical patterns. To ensure that a rule expresses a transition rule, we additionally require that each polynomial contains at least one primed and at least one unprimed variable. Finally, to avoid self‑referencing structures, a variable and its primed counterpart are not permitted to appear simultaneously within the same rule.

To explore the logical structure encoded in the data, we systematically generate Boolean polynomials from the available variables under the constraint that at most one cubic monomial may appear in each polynomial. This restriction keeps the search space expressive enough to capture nontrivial interactions while remaining computationally manageable. For every candidate polynomial we then evaluate how many of the observed transitions it vanishes on (the ``support''), thereby quantifying the extent to which the proposed rule is compatible with the empirical dynamics. If a polynomial vanished on all observed transitions, it would constitute an element of the corresponding ideal $\cal I$. In our search, however, no such simple polynomial was found. If we allow for the possibility of ``exceptional observations'' and remove a small number of transitions from the evaluation, the situation changes. In this relaxed setting we do find polynomials that vanish on a large fraction of the remaining observations. These high‑support rules, which capture the dominant logical tendencies of the system once rare deviations are excluded, are listed in Table~\ref{tab:simple-polys} (see Appendix~\ref{app:simple}).

\subsubsection{Possible biochemical interpretation}

Three short logical rules extracted from the descriptor dynamics show that PTP1B does not sample a
continuum of smoothly interconverting geometries, but instead switches between a few mutually
exclusive, cooperatively stabilized conformational states. Each descriptor represents a
C$\alpha$--C$\alpha$ distance, and values below threshold indicate near-distance configurations; the
rules therefore identify patterns of near-distances that are kinetically incompatible on short
timescales.

Two rules (Nos.~18 and~88 in Table~\ref{tab:simple-polys}) involve the descriptors A, H, and K and jointly
indicate coordinated allosteric coupling between the N-terminal loops and the $\alpha7$ helix.
Descriptor A (225--259), located in the $\alpha7$ region and implicated in WPD-loop regulation,
prevents transitions into states where both H (49--61; N-terminal loops)
and K (235--238; an $\alpha7$ allosteric hotspot) are in near-distance configurations. Moreover,
when A and H are near-distance simultaneously, the local $\alpha7$ packing represented by K cannot
form in the next step. Using the endomorphism property of Theorem~\ref{th:1}, this rule can be
written as $A'H'K=(AH)'K$, showing that the incompatibility is intrinsic to the combined state $AH$.
Together, these rules suggest at least two $\alpha7$ conformational modes --one associated with $AH$
and one with $K$-- likely separated by a kinetic barrier, consistent with the established allosteric
role of $\alpha7$ (\cite{choy2017}).

A third rule (No.~11 in Table~\ref{tab:simple-polys}) involves descriptor D (80--166), a long-range
near-distance between loop~11 and the catalytic core. When D is near-distance, the system does not
immediately transition into a configuration where both C (38--64; N-terminal loops) and J (66--142;
N-terminal to central-loop coupling) are near-distance. Thus, D, C, and J do not behave
independently on short timescales; instead, formation of D transiently restricts joint C/J
near-distance formation, indicating coupled dynamics among these regions. This is consistent with
reported communication between the N-terminal region, loop~11, and the catalytic core in PTP1B
(\cite{choy2017, hardie2023}).

Taken together, these rules reveal a consistent picture: PTP1B transitions between a small number of
discrete conformational macrostates, each characterized by specific patterns of near-distances. Certain combinations of near-distances are mutually exclusive, and the
logical constraints extracted from the data reflect the underlying allosteric architecture of the
protein, in agreement with extensive experimental and computational evidence by
\cite{choy2017,hardie2023,woods2024}.

\section{Conclusions}

In this work, we introduced an algebraic framework for analyzing observed processes by representing
state subsets through Boolean polynomials and by studying how these subsets evolve under the observed
transitions. This set-based perspective makes it possible to extract qualitative logical structure from data
without assuming determinism, predefined unchangeable state labels, or large statistical samples. The central object of
the framework is the transition function $\Phi$, which maps Boolean polynomials to Boolean polynomials
and thereby encodes how collections of states propagate under the observed dynamics.

A key theoretical contribution is the identification of the Boole-Koopman property, which describes
the arithmetic of $\Phi$ on Boolean rings and generalizes the linearity principles of Koopman operators.
We proved that $\Phi$ becomes a ring endomorphism  when the transition relation is left-unique.
In this case, all logically admissible rules about the process can be expressed as a Boolean polynomial
ideal ${\cal I}_p$ generated by the images of the feature variables. For general, also non-left-unique processes, the
corresponding ideal $\cal I$ is principal, providing a compact algebraic representation of all logical statements
consistent with the observed transitions.

Beyond these structural results, the framework offers a principled approach to feature selection:
Boolean descriptors can be chosen such that the induced state space preserves essential aspects of the
process logic, including Markovianity at the level of the reduced representation. This connects the
algebraic viewpoint to classical ideas of causal or predictive states and to minimal state-transition
structures known from computational mechanics.

While we illustrated the methodology using a biochemical trajectory and a data-driven
$\chi$-function, the applicability of the framework is far broader. Any process that can be observed as a
sequence of states --whether arising in biology, engineering, social systems, or algorithmic workflows--
can be analyzed in terms of the logical relations encoded by $\Phi$. The combination of Boolean
polynomial ideals, feature-based state representations, and algebraic transition rules provides a flexible
and semantically transparent toolset for understanding the logic behind observed processes across a wide
range of scientific domains.

\subsection*{Outlook}
The dynamics of the molecular trajectory analyzed in this work are explicitly reversible, as discussed in Sec.~\ref{sec:4.2}. The simulation scheme ensures that every observed transition can also occur in the opposite direction with same unconditioned probability. Within our approach, the symmetry is handled analytically: the $\chi$-function assigns a direction to each transition, and only the forward steps (those with increasing $\chi$-function values) are used to construct $\Phi$ and the corresponding ideal. As shown in Sec.~\ref{sec:m1}, the analyzed trajectory contains 1495 forward and 1505 backward steps, which approximately reflects this symmetry. Although, it is not clear whether this symmetry is according to the reversibility, to the modeling of the biochemical system, or to the numerical scheme applied.    This raises the question of whether the system’s reversibility can be expressed directly within the algebraic setup, in particular within the Boolean polynomial framework.

In Sec.~\ref{sec:m2}, we employed a multi-start greedy optimization scheme to identify an {\em as small as possible} set of descriptors that turns $\Phi$ into a ring endomorphism. In future work, however, we aim to develop a more systematic algorithmic approach. The biochemical functionality and interplay of the amino acids of PTP1B are still not fully understood. We therefore plan to extend our study with additional MD simulations of this biochemical system. 

Throughout this article, we assumed a finite set of observations. For continuous systems with a ``continuous set of possible transitions,'' one would in principle require a continuous set of variables, i.e., infinite Boolean rings. Not every ideal in such a ring is principal. In future work, we hope to incorporate these cases into the theoretical framework as well.

\section*{Contributions} 
The contributions of the authors were as follows:
\textbf{M.W.} conceptualized the main ideas, contributed to the proofs, and edited the manuscript. \textbf{M.Y.} worked on the proofs and theoretical aspects and developed the software for the algebraic analysis of the biochemical example. \textbf{T.G.} conceptualized the application of logical data analysis to protein molecules. The treatment of the biochemical example follows the procedure developed in his bachelor’s thesis. \textbf{F.Z.} modeled the biochemical example and provided the MD data as well as the computation of the $\chi$-function. \textbf{K.F.} conceptualized the semantic interpretation and the limitations of logical data analysis, in particular the distinction between $\mathcal{I}$ and $\mathcal{I}_p$. \textbf{F.F.} conceptualized the treatment of reversible systems from a physical perspective. \textbf{S.C.} conceptualized the biochemical system and its relevance, supervised the biochemical modeling and simulation, and integrated the interpretation of the algebraic results.

\section*{Acknowledgment}

The authors thank Alexander Sikorski for fruitful discussions about the role of logical data analysis. 

Furthermore, the authors gratefully acknowledge financial support from project A05 of the CRC~1114 \emph{Scaling Cascades in Complex Systems} (DFG project number 235221301). Additional support was provided by the Berlin Mathematics Research Center MATH+ (DFG project number 390685689, EXC-2046/2) and from the DaKoDi project (BMFTR project number 05M26ZAA). 

We acknowledge the use of Julia (\cite{Bezanson2017}) and the OSCAR system (\cite{OSCAR2021}) for all algebraic computations. MATLAB (\cite{MATLAB2024}) was used exclusively for figure generation. Molecular visualizations were produced with the Mol$^\ast$ Viewer by \cite{Sehnal2021} and PyMol \cite{PyMOL}.

\section*{Author declarations section}
The authors have no conflicts to disclose.

\section*{Data availability statement}
The data that support the findings of this study are available from the corresponding author upon reasonable request.

\appendix
\section*{Appendix}
\section{Unique Transitions}\label{app:unique}


{\scriptsize
\begin{longtable}[h!]{|c|cccccc|cccccc|c|}
\caption{91 different transition patterns are to be found in the simulation data of PTP1B. $1$ means ``near'', $0$ means ``not near''. Note that only ``forward'' transitions according to the $\chi$-values in Fig.~\ref{fig:chi} on page \pageref{fig:chi} are used. The variables are defined according to Tab.~\ref{tab:distances} on page \pageref{tab:distances}.}
\label{tab:uniqu-trans} \\
\hline
{\bf No.}&  {\bf A'} & {\bf B'}& {\bf C'}& {\bf D'} & {\bf E'} &{\bf F'} & {\bf A}& {\bf B}& {\bf C}& {\bf D}&{\bf E}&{\bf F}\\
\hline
1 & 0&0&0&0&0&0 & 0&0&0&0&0&0 \\ \hline
2 & 0&0&0&0&0&0 & 0&0&0&0&0&1 \\ \hline
3 & 0&0&0&0&0&0 & 0&0&0&0&1&1 \\ \hline
4 & 0&0&0&0&0&0 & 0&0&0&1&0&0 \\ \hline
5 & 0&0&0&0&0&0 & 0&0&1&1&0&0 \\ \hline
6 & 0&0&0&0&0&0 & 0&0&1&1&0&1 \\ \hline
7 & 0&0&0&0&0&0 & 0&0&1&1&1&1 \\ \hline
8 & 0&0&0&0&0&0 & 0&1&0&1&0&0 \\ \hline
9 & 0&0&0&0&0&0 & 0&1&0&1&1&0 \\ \hline
10 & 0&0&0&0&0&0 & 1&1&0&0&0&1 \\ \hline
11 & 0&0&0&0&0&0 & 1&1&0&1&0&0 \\ \hline
12 & 0&0&0&0&0&0 & 1&1&0&1&1&0 \\ \hline
13 & 0&0&0&0&0&0 & 1&1&1&0&0&1 \\ \hline
14 & 0&0&0&0&0&0 & 1&1&1&0&1&1 \\ \hline
15 & 0&0&0&0&0&0 & 1&1&1&1&0&1 \\ \hline
16 & 0&0&0&0&0&0 & 1&1&1&1&1&0 \\ \hline
17 & 0&0&0&0&0&1 & 0&0&0&0&0&0 \\ \hline
18 & 0&0&0&0&0&1 & 1&1&1&1&0&1 \\ \hline
19 & 0&0&0&0&0&1 & 1&1&1&1&1&1 \\ \hline
20 & 0&0&0&0&1&0 & 0&0&0&0&0&0 \\ \hline
21 & 0&0&0&0&1&0 & 1&1&1&1&1&1 \\ \hline
22 & 0&0&0&0&1&1 & 0&0&0&0&0&0 \\ \hline
23 & 0&0&0&0&1&1 & 1&1&1&1&1&1 \\ \hline
24 & 0&0&0&1&0&0 & 0&0&0&0&0&0 \\ \hline
25 & 0&0&0&1&0&0 & 0&0&0&1&0&0 \\ \hline
26 & 0&0&0&1&0&0 & 0&1&0&1&0&0 \\ \hline
27 & 0&0&0&1&0&0 & 1&1&0&1&0&0 \\ \hline
28 & 0&0&0&1&0&0 & 1&1&1&1&0&0 \\ \hline
29 & 0&0&0&1&0&0 & 1&1&1&1&0&1 \\ \hline
30 & 0&0&0&1&0&0 & 1&1&1&1&1&1 \\ \hline
31 & 0&0&1&1&0&0 & 0&0&0&0&0&0 \\ \hline
32 & 0&0&1&1&0&1 & 0&0&0&0&0&0 \\ \hline
33 & 0&0&1&1&1&1 & 0&0&0&0&0&0 \\ \hline
34 & 0&1&0&0&0&0 & 0&0&0&0&0&0 \\ \hline
35 & 0&1&0&1&0&0 & 0&0&0&0&0&0 \\ \hline
36 & 0&1&0&1&0&0 & 0&0&0&1&0&0 \\ \hline
37 & 0&1&0&1&0&0 & 1&1&1&1&0&1 \\ \hline
38 & 0&1&0&1&0&1 & 0&0&0&1&0&0 \\ \hline
39 & 0&1&1&0&1&1 & 1&1&1&1&1&1 \\ \hline
40 & 1&0&0&0&0&0 & 0&0&0&0&0&0 \\ \hline
41 & 1&0&0&0&0&1 & 0&0&0&0&0&0 \\ \hline
42 & 1&0&0&1&0&0 & 0&0&0&0&0&0 \\ \hline
43 & 1&0&0&1&0&1 & 1&1&0&1&0&1 \\ \hline
44 & 1&0&1&1&1&1 & 0&0&0&0&0&0 \\ \hline
45 & 1&1&0&0&0&1 & 0&0&0&0&0&0 \\ \hline
46 & 1&1&0&0&0&1 & 0&0&0&0&0&1 \\ \hline
47 & 1&1&0&0&0&1 & 1&0&0&0&0&0 \\ \hline
48 & 1&1&0&0&0&1 & 1&1&0&1&0&0 \\ \hline
49 & 1&1&0&0&0&1 & 1&1&1&1&1&1 \\ \hline
50 & 1&1&0&0&1&1 & 1&1&1&1&1&1 \\ \hline
51 & 1&1&0&1&0&0 & 0&0&0&0&0&0 \\ \hline
52 & 1&1&0&1&0&0 & 0&0&0&1&0&0 \\ \hline
53 & 1&1&0&1&0&0 & 1&1&0&0&0&1 \\ \hline
54 & 1&1&0&1&0&0 & 1&1&1&1&0&1 \\ \hline
55 & 1&1&0&1&0&1 & 0&0&0&0&0&0 \\ \hline
56 & 1&1&0&1&0&1 & 0&0&0&1&0&1 \\ \hline
57 & 1&1&0&1&0&1 & 0&1&0&1&0&0 \\ \hline
58 & 1&1&0&1&0&1 & 1&1&0&1&0&1 \\ \hline
59 & 1&1&0&1&0&1 & 1&1&1&1&0&1 \\ \hline
60 & 1&1&0&1&0&1 & 1&1&1&1&1&1 \\ \hline
61 & 1&1&1&0&0&1 & 0&0&0&0&0&0 \\ \hline
62 & 1&1&1&0&1&1 & 0&0&0&0&0&0 \\ \hline
63 & 1&1&1&0&1&1 & 0&0&0&0&0&1 \\ \hline
64 & 1&1&1&0&1&1 & 1&1&1&1&1&1 \\ \hline
65 & 1&1&1&1&0&0 & 1&1&0&1&0&1 \\ \hline
66 & 1&1&1&1&0&1 & 0&0&0&0&0&0 \\ \hline
67 & 1&1&1&1&0&1 & 0&0&0&0&0&1 \\ \hline
68 & 1&1&1&1&0&1 & 0&0&0&1&0&0 \\ \hline
69 & 1&1&1&1&0&1 & 0&1&0&0&0&0 \\ \hline
70 & 1&1&1&1&0&1 & 1&0&0&1&0&0 \\ \hline
71 & 1&1&1&1&0&1 & 1&1&0&0&0&1 \\ \hline
72 & 1&1&1&1&0&1 & 1&1&0&1&0&0 \\ \hline
73 & 1&1&1&1&0&1 & 1&1&0&1&0&1 \\ \hline
74 & 1&1&1&1&0&1 & 1&1&1&1&0&1 \\ \hline
75 & 1&1&1&1&0&1 & 1&1&1&1&1&1 \\ \hline
76 & 1&1&1&1&1&0 & 0&0&0&0&0&0 \\ \hline
77 & 1&1&1&1&1&0 & 0&0&0&1&0&0 \\ \hline
78 & 1&1&1&1&1&0 & 0&1&0&1&0&0 \\ \hline
79 & 1&1&1&1&1&0 & 0&1&0&1&0&1 \\ \hline
80 & 1&1&1&1&1&0 & 1&1&1&1&1&1 \\ \hline
81 & 1&1&1&1&1&1 & 0&0&0&0&0&0 \\ \hline
82 & 1&1&1&1&1&1 & 0&0&0&1&0&0 \\ \hline
83 & 1&1&1&1&1&1 & 0&0&0&1&1&0 \\ \hline
84 & 1&1&1&1&1&1 & 0&0&1&1&1&1 \\ \hline
85 & 1&1&1&1&1&1 & 1&0&1&1&1&1 \\ \hline
86 & 1&1&1&1&1&1 & 1&1&0&0&0&1 \\ \hline
87 & 1&1&1&1&1&1 & 1&1&0&1&0&1 \\ \hline
88 & 1&1&1&1&1&1 & 1&1&1&0&1&1 \\ \hline
89 & 1&1&1&1&1&1 & 1&1&1&1&0&1 \\ \hline
90 & 1&1&1&1&1&1 & 1&1&1&1&1&0 \\ \hline
91 & 1&1&1&1&1&1 & 1&1&1&1&1&1 \\ \hline
\end{longtable}
}

\section{Gröbner Basis} \label{app:Groebner}

{\tiny 
\begin{longtable}[h!]{|c|p{12cm}|}
\caption{Construction of a Gröbner basis with respect to the degree‑reverse‑lexicographic order given by the variable sequence $(A',B',C',D',E',F',A,B,C,D,E,F,G)$ in Sec.~\ref{sec:analysis1} on page \pageref{sec:analysis1}.}
\label{tab:gröbner-app} \\
\hline
\textbf{No.} & \textbf{polynomial} \\
\hline
1 & $A'B + B'B + A'F + B'F$ \\
\hline
2 & $E'A + B'B + E'B + F'B + B'F + F'F + AF + BF$ \\
\hline
3 & $C'A + E'A + C'B + E'B + AB + AC + BC + AD + BD + B$ \\
\hline
4 & $B'A + E'A + F'A + B'B + E'B + F'B + AC + BC$ \\
\hline
5 & $A'A + B'A + C'A + E'A + A'B + B'B + C'B + E'B + AB + AC + BC + AD + BD + B$ \\
\hline
6 & $A'C' + B'C' + A'E' + B'E'$ \\
\hline
7 & $DEF + DE + EF + E$ \\
\hline
8 & $AEF + BEF + AC + BC$ \\
\hline
9 & $E'EF + F'EF + DEF + E'E + F'E + DE + EF + E$ \\
\hline
10 & $D'EF + F'EF + D'E + F'E$ \\
\hline
11 & $C'EF + D'EF + C'E + D'E$ \\
\hline
12 & $B'EF + C'EF + B'E + C'E$ \\
\hline
13 & $A'EF + D'EF + A'E + D'E$ \\
\hline
14 & $CDF + CD + CF + C$ \\
\hline
15 & $ADF + BDF + AEF + BEF + AC + BC + AF + BF$ \\
\hline
16 & $A'DF + B'DF + A'F + B'F$ \\
\hline
17 & $BCF + B'DF + D'DF + CEF + A'C + D'C + BC + CE + A'F + B'F$ \\
\hline
18 & $ACF + BCF + AC + BC$ \\
\hline
19 & $F'CF + CDF + F'EF + BEF + F'C + CD + F'E + BE + CF + EF + C + E$ \\
\hline
20 & $E'CF + F'CF + CDF + E'C + F'C + CD + CF + C$ \\
\hline
21 & $D'CF + BCF + F'EF + BEF + CEF + D'C + BC + F'E + BE + CE + EF + E$ \\
\hline
22 & $C'CF + D'CF + F'CF + BCF + CDF + F'EF + BEF + CEF + C'C + D'C + F'C + BC + CD + F'E + BE + CE + CF + EF + C + E$ \\
\hline
23 & $B'CF + C'CF + E'CF + A'EF + C'EF + F'EF + BEF + B'C + C'C + E'C + A'E + C'E + F'E + BE + EF + E$ \\
\hline
24 & $A'CF + E'CF + F'CF + F'EF + BEF + A'C + E'C + F'C + F'E + BE + EF + E$ \\
\hline
25 & $ABF + AC + BC + AF$ \\
\hline
26 & $E'BF + F'EF + BEF + B'B + E'B + F'B + F'E + BE + B'F + F'F + EF + E$ \\
\hline
27 & $D'BF + F'BF + B'DF + D'DF + B'F + F'F$ \\
\hline
28 & $C'BF + F'BF + B'DF + C'DF + D'DF + F'DF + BDF + CEF + A'C + D'C + BC + CE + A'F + B'F + CF + DF$ \\
\hline
29 & $B'BF + E'BF + F'BF + F'EF + BEF + B'B + E'B + F'B + F'E + BE + EF + E$ \\
\hline
30 & $F'AF + F'BF + C'A + E'A + C'B + E'B + AB + AD + BD + B$ \\
\hline
31 & $D'AF + D'BF + AF + BF$ \\
\hline
32 & $B'F'F + D'F'F + E'F'F + B'DF + C'DF + F'DF + F'EF + BEF + CEF + B'B + E'B + F'B + B'C + AC + BC + CD + B'E + D'E + DE + B'F + C'F + AF + BF + CF + DF + EF + C + E$ \\
\hline
33 & $A'F'F + B'F'F + A'DF + B'DF + A'C + B'C + A'E + B'E$ \\
\hline
34 & $A'E'F + B'E'F + A'C' + B'C' + A'E' + B'E' + A'E + B'E$ \\
\hline
35 & $C'D'F + C'E'F + D'E'F + C'F$ \\
\hline
36 & $B'D'F + B'F'F + D'F'F + BCF + B'DF + D'DF + CEF + B'C + D'C + BC + CE + B'F$ \\
\hline
37 & $A'D'F + A'F'F + D'F'F + A'DF + B'DF + B'F$ \\
\hline
38 & $B'C'F + C'F$ \\
\hline
39 & $A'B'F + A'C + B'C + B'F$ \\
\hline
40 & $CDE + CEF + CE + DE + EF + E$ \\
\hline
41 & $BDE + ABF + CEF + AC + BC + BE + DE + AF + EF + E$ \\
\hline
42 & $ADE + BDE + ADF + BDF + AEF + BEF + AC + BC + AE + BE + AF + BF$ \\
\hline
43 & $F'DE + E'BF + BCF + D'DF + CEF + B'B + E'B + F'B + D'C + BC + CD + F'E + CE + B'F + F'F + CF + DF + C$ \\
\hline
44 & $E'DE + BCF + D'DF + F'EF + BEF + CEF + D'C + BC + CD + E'E + F'E + BE + CE + CF + DF + EF + C + E$ \\
\hline
45 & $D'DE + D'CF + D'DF + CDF + D'E + DF$ \\
\hline
46 & $C'DE + C'BF + F'BF + C'DF + D'DF + F'DF + BDF + F'EF + BEF + CEF + D'C + BC + CD + C'E + F'E + BE + CE + EF + C + E$ \\
\hline
47 & $B'DE + BCF + D'DF + F'EF + BEF + CEF + D'C + BC + CD + B'E + F'E + BE + CE + CF + DF + EF + C + E$ \\
\hline
48 & $A'DE + A'F'F + B'F'F + A'DF + F'EF + BEF + B'C + CD + B'E + F'E + BE + A'F + B'F + CF + DF + EF + C + E$ \\
\hline
49 & $BCE + BDE + BEF + BE + CE + DE + EF + E$ \\
\hline
50 & $ACE + BCE + ADE + BDE + AEF + BEF + AE + BE$ \\
\hline
51 & $F'CE + F'DE + BCF + D'DF + F'EF + CEF + D'C + BC + CD + F'E + CE + CF + DF + C$ \\
\hline
52 & $E'CE + BEF + E'E + BE + EF + E$ \\
\hline
53 & $D'CE + B'CF + C'CF + E'CF + D'EF + B'C + C'C + E'C$ \\
\hline
54 & $C'CE + E'CE + C'E + E'E$ \\
\hline
55 & $B'CE + E'BF + F'EF + B'B + E'B + F'B + B'E + F'E + B'F + F'F$ \\
\hline
56 & $A'CE + E'BF + F'EF + B'B + E'B + F'B + A'E + F'E + B'F + F'F$ \\
\hline
57 & $ABE + A'C'F + B'C'F + A'E'F + B'E'F + A'AF + B'AF + E'AF + F'EF + AEF + A'C' + B'C' + A'E' + B'E' + A'A + B'A + E'A + F'E + AE + BE + EF + E$ \\
\hline
58 & $F'BE + F'AF + C'BF + D'BF + F'BF + BCF + BDF + F'EF + B'A + C'A + F'A + C'B + E'B + AB + AC + BC + AD + BD + B'F + C'F + D'F + E'F + F'F + CF + DF + B$ \\
\hline
59 & $E'BE + E'CE + C'BF + D'BF + BCF + BDF + F'EF + BEF + B'B + E'B + F'B + F'E + BE + B'F + C'F + D'F + E'F + F'F + CF + DF + EF + E$ \\
\hline
60 & $D'BE + C'BF + D'BF + E'BF + BCF + BDF + BEF + D'E + BE + C'F + D'F + E'F + CF + DF + EF + E$ \\
\hline
61 & $C'BE + E'BE + C'E + E'E$ \\
\hline
62 & $B'BE + C'BE + E'BE + F'BE + B'E + C'E + E'E + F'E$ \\
\hline
63 & $F'AE + F'BE + ADF + BDF + AC + BC + AF + BF$ \\
\hline
64 & $D'AE + D'BE + D'AF + D'BF + AEF + BEF + AF + BF$ \\
\hline
65 & $E'F'E + B'F'F + D'F'F + C'BF + D'BF + BCF + D'DF + BDF + F'EF + BEF + CEF + B'B + E'B + F'B + B'C + CD + B'E + D'E + E'E + DE + C'F + E'F + F'F + EF + C + E$ \\
\hline
66 & $D'F'E + B'F'F + C'F'F + D'F'F + C'BF + F'BF + B'DF + C'DF + BDF + CEF + A'C + B'C + D'C + F'C + BC + B'E + CE + A'F + C'F + D'F + CF + DF$ \\
\hline
67 & $C'F'E + D'F'E + B'F'F + D'F'F + BCF + CEF + B'C + D'C + BC + B'E + C'E + CE + B'F + D'F$ \\
\hline
68 & $B'F'E + D'F'E + B'F'F + D'F'F + BCF + CEF + B'C + D'C + BC + CE + B'F + D'F$ \\
\hline
69 & $A'F'E + D'F'E + E'F'E + A'DE + A'D'F + A'F'F + D'F'F + C'BF + D'BF + A'DF + D'DF + BDF + B'B + E'B + F'B + A'C + D'C + BC + D'E + E'E + F'E + BE + CE + DE + A'F + B'F + C'F + D'F + E'F + F'F + CF + DF$ \\
\hline
70 & $D'E'E + D'E'F + B'DF + C'DF + D'DF + F'DF + E'E + B'F + C'F + D'F + E'F + F'F$ \\
\hline
71 & $C'E'E + D'E'E + C'DE + C'D'F + C'DF + D'DF + F'DF + F'EF + BEF + A'C + CD + C'E + F'E + BE + A'F + D'F + F'F + CF + DF + EF + C + E$ \\
\hline
72 & $B'E'E + D'E'E + B'E'F + D'E'F + B'DF + C'DF + D'DF + F'DF + B'F + C'F + D'F + F'F$ \\
\hline
73 & $A'E'E + B'E'E + A'DE + A'D'F + A'F'F + D'F'F + A'DF + F'EF + BEF + A'C + CD + B'E + F'E + BE + A'F + CF + DF + EF + C + E$ \\
\hline
74 & $C'D'E + C'E'E + D'E'E + C'DE + BCF + D'DF + F'EF + BEF + CEF + D'C + BC + CD + F'E + BE + CE + CF + DF + EF + C + E$ \\
\hline
75 & $B'D'E + E'F'E + C'BF + D'BF + D'DF + BDF + F'EF + BEF + B'B + E'B + F'B + D'C + BC + CD + D'E + E'E + CE + DE + B'F + C'F + D'F + E'F + F'F + EF + C + E$ \\
\hline
76 & $A'D'E + B'D'E$ \\
\hline
77 & $B'C'E + A'E'F + B'E'F + A'F'F + B'F'F + C'BF + F'BF + A'DF + C'DF + D'DF + F'DF + BDF + CEF + A'C' + B'C' + A'E' + B'E' + B'C + D'C + BC + C'E + CE + A'F + B'F + CF + DF$ \\
\hline
78 & $A'B'E + A'DE + B'DF + F'EF + BEF + A'C + CD + F'E + BE + A'F + B'F + CF + DF + EF + C + E$ \\
\hline
79 & $BCD + ADE + BDE + ADF + BDF + AEF + BEF + AC + CD + AE + BE + AF + BF + C$ \\
\hline
80 & $ACD + AC + CD + C$ \\
\hline
81 & $F'CD + F'CE + F'DE + BEF + F'C + BE + EF + E$ \\
\hline
82 & $E'CD + B'F'F + D'F'F + E'F'F + C'BF + F'BF + B'DF + D'DF + BDF + B'B + E'B + F'B + B'C + D'C + E'C + AC + B'E + D'E + F'E + BE + CE + DE + B'F + C'F + AF + BF + CF + DF$ \\
\hline
83 & $D'CD + D'DE + A'CF + B'CF + D'CF + E'CF + F'CF + BCF + CDF + A'EF + B'EF + D'EF + BEF + CEF + A'C + B'C + E'C + F'C + BC + CD + A'E + B'E + BE + CE + CF + EF + C + E$ \\
\hline
84 & $C'CD + C'E'E + D'E'E + C'F'E + D'F'E + E'F'E + C'DE + C'D'F + C'BF + F'BF + C'DF + D'DF + F'DF + BDF + F'EF + BEF + B'B + E'B + F'B + C'C + D'C + BC + CD + D'E + E'E + CE + DE + B'F + C'F + E'F + F'F + EF + C + E$ \\
\hline
85 & $B'CD + E'BE + B'DE + C'BF + D'BF + BCF + BDF + F'EF + B'B + E'B + F'B + B'C + B'E + E'E + F'E + B'F + C'F + D'F + E'F + F'F + CF + DF$ \\
\hline
86 & $A'CD + A'DF + F'EF + BEF + CD + F'E + BE + CF + DF + EF + C + E$ \\
\hline
87 & $ABD + D'AE + D'BE + ADE + BDE + D'AF + D'BF + ADF + AEF + BEF + AB + AE + BE + BF$ \\
\hline
88 & $F'BD + D'BE + F'BF + BCF + F'DF + BEF + F'B + BD + D'E + BE + BF + CF + DF + EF + B + E$ \\
\hline
89 & $E'BD + C'BF + D'BF + BCF + E'DF + BDF + A'B + B'B + E'B + A'F + B'F + C'F + D'F + E'F + CF + DF$ \\
\hline
90 & $D'BD + BCD + D'BE + D'DE + D'BF + C'CF + E'CF + CDF + F'EF + CEF + D'B + C'C + D'C + E'C + BD + CD + F'E + CE + BF + CF + B + C$ \\
\hline
91 & $C'BD + E'BD + D'BE + D'BF + BCF + C'DF + E'DF + BEF + C'B + E'B + BD + D'E + BE + C'F + D'F + E'F + BF + CF + DF + EF + B + E$ \\
\hline
92 & $B'BD + D'BE + F'BF + BCF + B'DF + BEF + B'B + BD + D'E + BE + B'F + F'F + BF + CF + DF + EF + B + E$ \\
\hline
93 & $F'AD + F'BD + B'AE + C'BE + E'BE + F'BE + F'A + F'B + AC + BC + AD + BD + B'E + C'E + E'E + F'E + A + B$ \\
\hline
94 & $D'AD + D'BE + D'BF + BCF + D'DF + BDF + BEF + D'A + D'E + BE + CF + DF + EF + E$ \\
\hline
95 & $D'F'D + D'F'F + C'BF + D'BF + BDF + F'A + B'B + C'B + F'B + AB + F'D + BD + B'F + D'F + F'F + BF + A + B$ \\
\hline
96 & $C'F'D + E'F'D + D'E'E + D'E'F + B'F'F + C'F'F + D'F'F + C'BF + F'BF + B'DF + C'DF + F'DF + BDF + F'EF + BEF + B'B + E'B + F'B + A'C + B'C + D'C + AC + C'D + E'D + CD + B'E + D'E + E'E + CE + DE + A'F + B'F + C'F + D'F + F'F + AF + BF + EF + C + E$ \\
\hline
97 & $B'F'D + B'F'F + F'D + F'F$ \\
\hline
98 & $A'F'D + C'F'D + A'E'E + B'E'E + A'F'E + D'F'E + E'F'E + A'F'F + C'F'F + C'BF + D'BF + BCF + D'DF + F'EF + BEF + C'B + E'B + F'B + D'C + BC + CD + B'E + D'E + E'E + CE + DE + D'F + E'F + F'F + CF + DF + EF + C + E$ \\
\hline
99 & $D'E'D + C'F'D + E'F'D + D'E'F + C'F'F + E'F'F + D'BF + F'BF + C'DF + F'DF + C'D + D'F$ \\
\hline
100 & $C'E'D + D'E'E + C'E'F + D'E'F + B'F'F + D'F'F + E'F'F + D'DF + F'EF + BEF + CEF + B'B + E'B + F'B + B'C + AC + BC + E'D + CD + B'E + D'E + E'E + DE + D'F + F'F + AF + BF + CF + DF + EF + C + E$ \\
\hline
101 & $B'E'D + C'F'D + E'F'D + B'E'E + D'E'E + D'E'F + C'F'F + E'F'F + B'DF + C'DF + D'DF + F'DF + C'D + B'F + D'F + F'F$ \\
\hline
102 & $A'E'D + B'E'F + E'D + A'E + B'E + E'F$ \\
\hline
103 & $C'D'D + D'F'D + C'D'F + D'F'F + C'BF + F'BF + C'DF + F'DF + BDF + F'A + B'B + C'B + F'B + AB + C'D + F'D + BD + B'F + F'F + BF + A + B$ \\
\hline
104 & $B'D'D + C'D'D + D'F'D + B'CD + E'BE + B'D'F + C'D'F + D'F'F + C'BF + D'BF + B'DF + C'DF + F'DF + BDF + BEF + CEF + B'B + E'B + F'B + B'C + D'C + BC + B'D + C'D + F'D + CD + E'E + BE + CE + B'F + C'F + E'F + F'F + EF + C + E$ \\
\hline
105 & $A'D'D + A'D'F + C'BF + F'BF + A'DF + D'DF + BDF + F'A + B'B + C'B + F'B + AB + A'D + BD + B'F + D'F + F'F + BF + A + B$ \\
\hline
106 & $B'C'D + C'D$ \\
\hline
107 & $A'B'D + A'B'F + A'D + A'F$ \\
\hline
108 & $ABC + ACE + BCE + AC$ \\
\hline
109 & $F'BC + F'BD + BCD + ABE + B'AF + E'AF + F'AF + B'BF + E'BF + BCF + F'DF + AEF + BEF + B'A + E'A + F'A + B'B + E'B + F'C + BC + BD + CD + AE + BF + CF + DF + B + C$ \\
\hline
110 & $E'BC + E'BD + E'BE + C'BF + D'BF + BCF + E'DF + BDF + BEF + E'B + E'C + E'E + BE + C'F + D'F + E'F + CF + DF + EF + E$ \\
\hline
111 & $D'BC + D'BE + B'CF + C'CF + E'CF + B'EF + C'EF + D'EF + B'C + C'C + D'C + E'C + B'E + C'E$ \\
\hline
112 & $C'BC + E'BC + C'BD + E'BD + D'BE + D'BF + BCF + C'DF + E'DF + BEF + C'B + E'B + C'C + E'C + BD + D'E + BE + C'F + D'F + E'F + BF + CF + DF + EF + B + E$ \\
\hline
113 & $B'BC + B'BD + B'AE + B'BE + F'BF + BCF + B'DF + B'B + B'C + AC + BC + BD + B'F + F'F + BF + CF + DF + B$ \\
\hline
114 & $F'AC + D'AD + F'AD + D'BE + ADE + BDE + D'BF + F'BF + D'DF + F'DF + ADF + AEF + D'A + F'A + F'C + AD + D'E + AE + AF + EF + A + E$ \\
\hline
115 & $D'AC + D'AE + BEF + D'C + D'E + BE + EF + E$ \\
\hline
116 & $E'F'C + A'D'D + A'F'D + E'F'D + E'CD + A'E'E + B'E'E + A'F'E + D'F'E + E'F'E + A'D'F + A'F'F + C'BF + D'BF + BCF + A'DF + C'DF + D'DF + F'DF + CEF + F'A + B'B + E'B + AB + AC + BC + A'D + C'D + E'D + BD + B'E + D'E + E'E + F'E + BE + DE + B'F + C'F + E'F + AF + CF + DF + A + B$ \\
\hline
117 & $D'F'C + F'BC + D'F'D + F'BD + BCD + A'C'F + B'C'F + A'E'F + B'E'F + B'AF + B'BF + C'BF + ABF + BCF + F'DF + BDF + A'C' + B'C' + A'E' + B'E' + B'A + B'B + C'B + AB + BC + F'D + CD + AF + CF + DF + A + C$ \\
\hline
118 & $C'F'C + E'F'C + C'D'D + C'F'D + D'F'D + E'F'D + C'CD + E'CD + C'D'F + D'F'F + C'BF + F'BF + BCF + C'DF + D'DF + BDF + CEF + C'A + E'A + F'A + B'B + E'B + F'B + D'C + F'C + BC + E'D + F'D + AD + CE + B'F + F'F + AF + A$ \\
\hline
119 & $B'F'C + B'F'D + BCF + B'DF + D'DF + CEF + B'C + D'C + F'C + BC + F'D + CE$ \\
\hline
120 & $A'F'C + E'F'C + A'F'D + E'F'D + A'CD + E'CD + C'BF + F'BF + BCF + A'DF + C'DF + D'DF + F'DF + CEF + B'B + C'B + D'C + F'C + AC + C'D + E'D + CE + B'F + F'F + AF + BF$ \\
\hline
121 & $D'E'C + D'E'D + E'CD + E'BE + C'BF + D'BF + D'DF + BDF + BEF + CEF + B'B + E'B + F'B + D'C + BC + E'D + CD + E'E + BE + CE + B'F + C'F + D'F + E'F + F'F + EF + C + E$ \\
\hline
122 & $C'E'C + C'F'D + E'F'D + C'D'F + D'E'F + B'F'F + C'F'F + D'F'F + C'BF + F'BF + D'DF + BDF + F'EF + BEF + B'B + E'B + F'B + A'C + B'C + D'C + E'C + AC + C'D + E'D + CD + B'E + D'E + CE + DE + A'F + C'F + AF + BF + EF + C + E$ \\
\hline
123 & $B'E'C + B'F'C + B'E'D + B'F'D + E'CD + B'DF + F'EF + BEF + B'C + F'C + E'D + F'D + CD + F'E + BE + CF + DF + EF + C + E$ \\
\hline
124 & $A'E'C + B'E'E + A'E'F + B'E'F + E'C + E'E$ \\
\hline
125 & $C'D'C + E'BC + B'D'D + D'F'D + E'BD + B'CD + C'CD + E'BE + F'BE + B'D'F + C'D'F + D'F'F + E'BF + B'DF + C'DF + D'DF + E'DF + F'DF + A'A + C'A + F'A + A'B + C'B + E'B + F'B + AB + B'C + E'C + B'D + F'D + AD + BD + E'E + F'E + D'F + B$ \\
\hline
126 & $B'D'C + B'D'D + B'CE + C'BF + F'BF + BDF + BEF + B'A + C'A + B'C + B'D + AD + B'E + BE + B'F + F'F + BF + EF + A + E$ \\
\hline
127 & $A'D'C + A'D'D + A'CD + C'BF + F'BF + BCF + D'DF + BDF + F'EF + BEF + CEF + F'A + B'B + C'B + F'B + AB + D'C + BC + A'D + BD + CD + F'E + BE + CE + B'F + F'F + BF + CF + DF + EF + A + B + C + E$ \\
\hline
128 & $B'C'C + C'F'C + E'F'C + B'C'D + C'D'D + C'F'D + D'F'D + E'F'D + E'CD + B'DE + C'D'F + D'F'F + C'BF + F'BF + BCF + C'DF + D'DF + BDF + CEF + C'A + F'A + D'C + F'C + BC + C'D + E'D + F'D + AD + B'E + CE + BF + A$ \\
\hline
129 & $A'B'C + A'B'D + A'DF + B'DF + B'C + A'D$ \\
\hline
130 & $F'AB + ABD + F'AE + F'BE + ADE + BDE + ADF + AEF + BEF + F'A + AE + BE + AF + A$ \\
\hline
131 & $D'AB + D'AE + D'BE + ADF + AEF + BEF + D'A + AB + AD + AF$ \\
\hline
132 & $E'F'B + A'B'C + A'B'D + E'F'F + A'DF + B'DF + A'B + E'B + F'B + B'C + A'D + A'F + E'F + F'F$ \\
\hline
133 & $D'F'B + D'F'C + D'F'D + D'F'F + A'AF + B'AF + C'AF + C'BF + D'BF + E'BF + F'BF + ABF + ADF + BDF + F'EF + BEF + A'A + B'A + C'A + C'B + E'B + F'B + AB + F'C + F'D + AD + BD + F'E + BE + D'F + BF + EF + B + E$ \\
\hline
134 & $C'F'B + E'F'B + C'F'F + E'F'F + C'B + E'B + C'F + E'F$ \\
\hline
135 & $B'F'B + E'AB + C'CE + E'CE + B'F'F + E'BF + F'EF + BEF + E'A + B'B + E'B + AC + BC + C'E + E'E + F'E + BE + B'F + EF + E$ \\
\hline
136 & $D'E'B + C'D'C + B'D'D + D'F'D + B'CD + C'CD + E'BE + F'BE + B'D'F + C'D'F + D'E'F + D'F'F + C'BF + D'BF + E'BF + BCF + B'DF + C'DF + D'DF + F'DF + BDF + F'EF + BEF + B'B + F'B + B'C + B'D + F'D + E'E + BE + B'F + C'F + E'F + F'F + CF + DF + EF + E$ \\
\hline
137 & $C'E'B + F'BE + C'E'F + C'BF + D'BF + E'BF + BCF + BDF + BEF + E'B + F'E + BE + C'F + D'F + CF + DF + EF + E$ \\
\hline
138 & $B'E'B + E'F'B + C'D'D + D'F'D + E'BE + C'D'F + B'E'F + D'F'F + E'F'F + D'BF + F'BF + BCF + C'DF + F'DF + F'EF + E'A + F'A + C'B + AB + C'D + F'D + BD + E'E + F'E + C'F + D'F + E'F + AF + CF + DF + A + B$ \\
\hline
139 & $C'D'B + D'E'B + D'BE + C'CE + E'CE + C'D'F + D'E'F + C'BF + D'BF + E'BF + BCF + BDF + BEF + C'B + E'B + C'E + D'E + E'E + BE + D'F + CF + DF + EF + E$ \\
\hline
140 & $B'D'B + B'D'F + F'AF + C'BF + D'BF + E'BF + F'BF + BDF + F'EF + BEF + F'A + B'B + C'B + E'B + AB + AC + BC + BD + F'E + BE + B'F + D'F + F'F + BF + EF + A + B + E$ \\
\hline
141 & $B'C'B + B'E'B + D'E'B + C'F'B + E'F'B + C'D'C + B'D'D + D'F'D + B'CD + C'CD + D'BE + E'BE + B'C'F + B'D'F + C'D'F + B'E'F + D'E'F + C'F'F + D'F'F + E'F'F + C'BF + D'BF + BCF + B'DF + C'DF + D'DF + F'DF + BDF + E'B + B'C + B'D + F'D + D'E + E'E + C'F + E'F + CF + DF$ \\
\hline
142 & $D'F'A + F'AC + F'AD + BCD + F'AE + F'BE + D'F'F + F'AF + C'BF + D'BF + E'BF + ABF + BCF + F'DF + F'EF + BEF + F'A + C'B + E'B + AB + F'C + BC + BD + CD + F'E + BE + D'F + AF + BF + CF + DF + EF + A + B + C + E$ \\
\hline
143 & $C'E'F' + D'E'F' + C'E'D + D'E'E + C'D'F + B'F'F + D'F'F + E'F'F + D'DF + F'EF + BEF + CEF + C'E' + D'E' + B'B + E'B + F'B + B'C + AC + BC + E'D + CD + B'E + D'E + E'E + DE + C'F + D'F + F'F + AF + BF + CF + DF + EF + C + E$ \\
\hline
144 & $B'E'F' + D'E'F' + B'E'D + C'F'D + E'F'D + B'E'E + D'E'E + E'F'E + D'E'F + B'F'F + C'F'F + D'F'F + E'F'F + C'BF + F'BF + BCF + C'DF + D'DF + F'DF + BDF + F'EF + BEF + CEF + B'E' + D'E' + B'B + E'B + F'B + B'C + C'D + CD + B'E + D'E + E'E + DE + C'F + D'F + E'F + F'F + EF + C + E$ \\
\hline
145 & $A'E'F' + D'E'F' + A'E'C + A'E'D + B'F'F + D'F'F + E'F'F + C'BF + F'BF + D'DF + BDF + F'EF + BEF + A'E' + D'E' + B'B + E'B + F'B + A'C + B'C + D'C + E'C + AC + E'D + CD + B'E + D'E + CE + DE + A'F + C'F + AF + BF + EF + C + E$ \\
\hline
146 & $C'D'F' + E'F'B + B'F'C + B'F'D + B'D'E + D'F'E + C'F'F + E'F'F + B'DF + F'DF + C'D' + C'F' + A'B + E'B + F'B + B'C + F'D + A'F + C'F + E'F + F'F + C'$ \\
\hline
147 & $B'D'F' + C'D'F' + D'E'F' + B'F'C + B'F'D + B'C'F + BCF + D'DF + F'DF + CEF + B'C' + C'D' + D'E' + D'F' + D'C + AC + F'D + CE + C'F + AF + BF + C'$ \\
\hline
148 & $A'D'F' + D'E'F' + E'F'B + A'D'C + A'F'C + A'F'D + A'CD + A'D'E + D'F'E + B'C'F + A'D'F + A'E'F + B'E'F + C'F'F + E'F'F + BCF + A'DF + F'EF + BEF + CEF + B'C' + A'E' + B'E' + D'E' + C'F' + D'F' + A'B + E'B + F'B + D'C + F'C + AC + F'D + CD + F'E + BE + CE + A'F + D'F + E'F + F'F + AF + BF + CF + DF + EF + C + E$ \\
\hline
149 & $B'C'F' + D'E'F' + BCF + D'DF + F'DF + CEF + B'C' + D'E' + D'C + F'C + AC + CE + AF + BF$ \\
\hline
150 & $A'B'F' + C'F'D + A'B'F + A'D'F + B'F'F + C'F'F + D'F'F + BCF + BDF + B'F' + B'B + C'B + F'D + B'F + C'F + F'F + CF + DF$ \\
\hline
151 & $C'D'E' + B'F'C + C'D'D + B'F'D + D'F'D + C'D'F + D'F'F + C'BF + F'BF + BCF + B'DF + C'DF + D'DF + F'DF + BDF + CEF + D'E' + F'A + B'B + C'B + F'B + AB + B'C + D'C + F'C + BC + C'D + BD + CE + B'F + F'F + BF + A + B$ \\
\hline
152 & $B'D'E' + A'B'C + A'F'C + E'F'C + A'B'D + A'F'D + D'F'D + E'F'D + A'CD + E'CD + B'E'F + C'E'F + D'F'F + D'BF + F'BF + BCF + B'DF + C'DF + D'DF + F'DF + BDF + CEF + B'E' + C'E' + D'E' + F'A + A'B + B'B + F'B + AB + B'C + D'C + F'C + AC + A'D + C'D + E'D + F'D + BD + CE + A'F + B'F + D'F + AF + A + B$ \\
\hline
153 & $A'D'E' + B'D'E' + A'F'C + E'F'C + A'D'D + A'F'D + E'F'D + E'CD + A'D'F + A'E'F + B'E'F + BCF + A'DF + C'DF + F'DF + BDF + F'EF + BEF + CEF + A'E' + B'E' + F'A + A'B + B'B + F'B + AB + D'C + F'C + AC + A'D + C'D + E'D + BD + CD + F'E + BE + CE + A'F + B'F + D'F + AF + CF + DF + EF + A + B + C + E$ \\
\hline
154 & $B'C'E' + B'E'F + C'E'F + B'E'$ \\
\hline
155 & $A'B'E' + B'E' + A'E + B'E$ \\
\hline
156 & $B'C'D' + B'D'E' + C'D'E' + C'D'D + D'F'D + B'DE + B'C'F + C'D'F + B'E'F + C'E'F + D'F'F + C'BF + F'BF + BCF + C'DF + D'DF + F'DF + BDF + F'EF + BEF + CEF + B'C' + C'D' + B'E' + C'E' + F'A + B'B + C'B + F'B + AB + D'C + BC + C'D + F'D + BD + CD + B'E + F'E + BE + CE + B'F + C'F + F'F + BF + CF + DF + EF + C' + A + B + C + E$ \\
\hline
157 & $A'B'D' + D'E'F' + A'CD + B'D'E + D'F'E + A'B'F + B'C'F + A'D'F + B'F'F + C'F'F + D'F'F + BCF + A'DF + B'DF + D'DF + F'EF + BEF + CEF + A'B' + B'C' + D'E' + B'F' + C'F' + D'F' + B'C + D'C + AC + CD + F'E + BE + CE + AF + BF + CF + DF + EF + C + E$ \\
\hline
158 & $C'D'E' + B'F'C + C'D'D + B'F'D + D'F'D + C'D'F + D'F'F + C'BF + F'BF + BCF + B'DF + C'DF + D'DF + F'DF + BDF + CEF + D'E' + F'A + B'B + C'B + F'B + AB + B'C + D'C + F'C + BC + C'D + BD + CE + B'F + F'F + BF + A + B$ \\
\hline
159 & $B'D'E' + A'B'C + A'F'C + E'F'C + A'B'D + A'F'D + D'F'D + E'F'D + A'CD + E'CD + B'E'F + C'E'F + D'F'F + D'BF + F'BF + BCF + B'DF + C'DF + D'DF + F'DF + BDF + CEF + B'E' + C'E' + D'E' + F'A + A'B + B'B + F'B + AB + B'C + D'C + F'C + AC + A'D + C'D + E'D + F'D + BD + CE + A'F + B'F + D'F + AF + A + B$ \\
\hline
160 & $A'D'E' + B'D'E' + A'F'C + E'F'C + A'D'D + A'F'D + E'F'D + E'CD + A'D'F + A'E'F + B'E'F + BCF + A'DF + C'DF + F'DF + BDF + F'EF + BEF + CEF + A'E' + B'E' + F'A + A'B + B'B + F'B + AB + D'C + F'C + AC + A'D + C'D + E'D + BD + CD + F'E + BE + CE + A'F + B'F + D'F + AF + CF + DF + EF + A + B + C + E$ \\
\hline
161 & $B'C'E' + B'E'F + C'E'F + B'E'$ \\
\hline
162 & $A'B'E' + B'E' + A'E + B'E$ \\
\hline
163 & $B'C'D' + B'D'E' + C'D'E' + C'D'D + D'F'D + B'DE + B'C'F + C'D'F + B'E'F + C'E'F + D'F'F + C'BF + F'BF + BCF + C'DF + D'DF + F'DF + BDF + F'EF + BEF + CEF + B'C' + C'D' + B'E' + C'E' + F'A + B'B + C'B + F'B + AB + D'C + BC + C'D + F'D + BD + CD + B'E + F'E + BE + CE + B'F + C'F + F'F + BF + CF + DF + EF + C' + A + B + C + E$ \\
\hline
164 & $A'B'D' + D'E'F' + A'CD + B'D'E + D'F'E + A'B'F + B'C'F + A'D'F + B'F'F + C'F'F + D'F'F + BCF + A'DF + B'DF + D'DF + F'EF + BEF + CEF + A'B' + B'C' + D'E' + B'F' + C'F' + D'F' + B'C + D'C + AC + CD + F'E + BE + CE + AF + BF + CF + DF + EF + C + E$ \\
\hline
165 & $E'F'DF + C'E'A + D'E'C + B'F'C + E'F'C + E'BC + B'D'D + D'E'D + B'F'D + E'BD + E'BE + B'DE + B'D'F + C'E'F + D'BF + F'BF + BCF + D'DF + F'EF + C'A + E'A + F'A + E'B + B'C + E'C + F'C + B'D + E'D + F'D + AD + CD + B'E + E'E + F'E + C'F + BF + A + C$ \\
\hline
166 & $D'E'F'F + C'D'F' + C'F'C + E'F'C + C'D'D + C'F'D + D'F'D + E'F'D + B'CD + C'CD + E'CD + B'DE + C'D'F + D'E'F + C'F'F + D'F'F + C'BF + F'BF + C'DF + F'DF + BDF + C'D' + C'F' + C'A + E'A + F'A + B'B + E'B + F'B + B'C + AC + BC + E'D + F'D + AD + B'E + B'F + C'F + F'F + BF + C' + A$ \\
\hline
\end{longtable}
}

\section{Observed and non-observable patterns}
\label{app:observed}


{\scriptsize
\begin{longtable}{|c|c|c|c|c|c|c|c|}
\caption{All $16$ theoretically possible patterns of the variables $E,F, D',$ and $F'$ defined according to Tab.~\ref{tab:distances} on page \pageref{tab:distances} are listed. We calculate the polynomial value of $(D'+F')(F+1)E$ for each pattern and whether this pattern is possibly observable (if the polynomial value is $0$) and whether it is really observed. This table explains the implication in the text. A logical rule which can be formulated for all observed transitions from looking at the two rows with polynomial value $1$ (which are, thus, surely not observable) is the following: {$D'=1$ XOR $F'=1 \Rightarrow$ $E=0$ OR $F=1$}. The pre-condition of this rule is not applicable to each row which is also shown in the table. }
\label{tab:observed} \\
\hline
\textbf{D'} & \textbf{F'} & \textbf{E} &\textbf{F} & \textbf{polynomial value} & \textbf{pattern observable} & \textbf{pattern observed}& \textbf{pre-condition applicable}\\ \hline
0 & 0 & 0 & 0 & 0 & maybe & yes& no \\ \hline
0 & 0 & 0 & 1 & 0 & maybe & yes& no\\ \hline
0 & 0 & 1 & 0 & 0 & maybe & yes& no\\ \hline
0 & 0 & 1 & 1 & 0 & maybe & yes& no\\ \hline
0 & 1 & 0 & 0 & 0 & maybe &yes&yes\\ \hline
0 & 1 & 0 & 1 & 0 & maybe &yes&yes\\ \hline
0 & 1 & 1 & 0 & 1 & surely not & no& not observed\\ \hline
0 & 1 & 1 & 1 & 0 & maybe &yes&yes\\ \hline
1 & 0 & 0 & 0 & 0 & maybe &yes&yes\\ \hline
1 & 0 & 0 & 1 & 0 & maybe &yes&yes\\ \hline
1 & 0 & 1 & 0 & 1 & surely not & no& not observed\\ \hline
1 & 0 & 1 & 1 & 0 & maybe &yes&yes\\ \hline
1 & 1 & 0 & 0 & 0 & maybe &yes& no\\ \hline
1 & 1 & 0 & 1 & 0 & maybe &yes&no\\ \hline
1 & 1 & 1 & 0 & 0 & maybe &yes&no\\ \hline
1 & 1 & 1 & 1 & 0 & maybe &yes&no \\ \hline
\end{longtable}
}
Equivalent logical rules with various pre-conditions can be formulated. Another example is: $E=1$ AND $F=0 \Rightarrow D'=F'$.  

\section{Testing simple polynomials}
\label{app:simple}


{\scriptsize
\begin{longtable}{|c|p{7cm}|c|}
\caption{Systematically generated Boolean polynomials are listed containing at most cubic monomials and satisfying the structural constraints described in the text. For each polynomial we record how many of the observed transitions it vanishes on. While no polynomial vanishes on all observed transitions, several high‑support rules emerge once rare exception observations are removed. The variables are defined in Tab.~\ref{tab:descend} on page \pageref{tab:descend}. The top 100 polynomials  are listed.}
\label{tab:simple-polys} \\
\hline
\textbf{No.} & \textbf{polynomial} & \textbf{support} \\
\hline
1 & AP' + ADP' & 1367 \\ \hline
2 & FP' + DFP' & 1367 \\ \hline
3 & L + B'L + LP + B'LP & 1366 \\ \hline
4 & DJ' + DJ'L' & 1364 \\ \hline
5 & FJ + A'FJ & 1364 \\ \hline
6 & C' + D + J' + C'D + C'J' + DJ' + C'DJ' + 1 & 1361 \\ \hline
7 & P' + C'P' + DP' + C'DP' & 1360 \\ \hline
8 & A'H' + A'GH' & 1359 \\ \hline
9 & EJ' + EJ'L' & 1359 \\ \hline
10 & L' + DL' + J'L' + DJ'L' & 1359 \\ \hline
11 & CD'J & 1358 \\ \hline
12 & AO' + AF'O' & 1358 \\ \hline
13 & A' + A'F' + A'G + A'F'G & 1358 \\ \hline
14 & L' + BL' + J'L' + BJ'L' & 1358 \\ \hline
15 & AO' + AFO' & 1357 \\ \hline
16 & F'P' + DF'P' & 1357 \\ \hline
17 & F' + A'F' + F'I + A'F'I & 1357 \\ \hline
18 & A'HK & 1356 \\ \hline
19 & F'K + AF'K & 1356 \\ \hline
20 & LO' + BLO' & 1356 \\ \hline
21 & A' + A'D + A'E' + A'DE' & 1356 \\ \hline
22 & F + DF + FJ' + DFJ' & 1356 \\ \hline
23 & K + B'K + IK + B'IK & 1356 \\ \hline
24 & AP' + AD'P' & 1355 \\ \hline
25 & A'B + A'BF & 1355 \\ \hline
26 & A'K + A'F'K & 1355 \\ \hline
27 & A + AE + AF' + AEF' & 1355 \\ \hline
28 & C' + B'C' + C'I + B'C'I & 1355 \\ \hline
29 & F + A'F + FI + A'FI & 1355 \\ \hline
30 & K + BK + KP' + BKP' & 1355 \\ \hline
31 & K + I'K + KL' + I'KL' & 1355 \\ \hline
32 & AB' + AB'F' & 1354 \\ \hline
33 & B'I + B'C'I & 1354 \\ \hline
34 & CJ' + CJ'L' & 1354 \\ \hline
35 & FK' + DFK' & 1354 \\ \hline
36 & B' + B'C' + B'D + B'C'D & 1354 \\ \hline
37 & B' + B'C' + B'G + B'C'G & 1354 \\ \hline
38 & C' + B'C' + C'G + B'C'G & 1354 \\ \hline
39 & F + A'F + BF + A'BF & 1354 \\ \hline
40 & F' + F'G + F'I + F'GI & 1354 \\ \hline
41 & K + DK + J'K + DJ'K & 1354 \\ \hline
42 & L + B'L + JL + B'JL & 1354 \\ \hline
43 & P' + DP' + M'P' + DM'P' & 1354 \\ \hline
44 & A'P' + A'DP' & 1353 \\ \hline
45 & EF' + D'EF' & 1353 \\ \hline
46 & KP' + DKP' & 1353 \\ \hline
47 & A' + A'F + A'G + A'FG & 1353 \\ \hline
48 & B' + B'C' + B'F + B'C'F & 1353 \\ \hline
49 & P' + DP' + O'P' + DO'P' & 1353 \\ \hline
50 & A' + H' + I + A'H' + A'I + H'I + A'H'I + 1 & 1353 \\ \hline
51 & C + D + J' + CD + CJ' + DJ' + CDJ' + 1 & 1353 \\ \hline
52 & A'C + A'CF' & 1352 \\ \hline
53 & A'C + A'CG & 1352 \\ \hline
54 & A'H + A'HL' & 1352 \\ \hline
55 & A'P + A'DP & 1352 \\ \hline
56 & A'P' + A'G'P' & 1352 \\ \hline
57 & CK + CI'K & 1352 \\ \hline
58 & CO' + BCO' & 1352 \\ \hline
59 & EF' + A'EF' & 1352 \\ \hline
60 & EJ + A'EJ & 1352 \\ \hline
61 & FK' + AFK' & 1352 \\ \hline
62 & F'L' + DF'L' & 1352 \\ \hline
63 & JP' + DJP' & 1352 \\ \hline
64 & J'P + J'L'P & 1352 \\ \hline
65 & KL' + J'KL' & 1352 \\ \hline
66 & A + AF' + AG + AF'G & 1352 \\ \hline
67 & C + B'C + CI + B'CI & 1352 \\ \hline
68 & C + CG + CI' + CGI' & 1352 \\ \hline
69 & F + B'F + DF + B'DF & 1352 \\ \hline
70 & F' + AF' + B'F' + AB'F' & 1352 \\ \hline
71 & F' + AF' + F'O' + AF'O' & 1352 \\ \hline
72 & J' + IJ' + J'L' + IJ'L' & 1352 \\ \hline
73 & L' + BL' + L'P' + BL'P' & 1352 \\ \hline
74 & P' + DP' + O'P' + DO'P' & 1352 \\ \hline
75 & A'H + A'GH & 1351 \\ \hline
76 & C'F' + AC'F' & 1351 \\ \hline
77 & D'E + AD'E & 1351 \\ \hline
78 & D'J + D'JL & 1351 \\ \hline
79 & D'K + D'KP' & 1351 \\ \hline
80 & F'P + DF'P & 1351 \\ \hline
81 & J'N + J'L'N & 1351 \\ \hline
82 & A + AF' + AL + AF'L & 1351 \\ \hline
83 & A' + A'D + A'J' + A'DJ' & 1351 \\ \hline
84 & C + CG' + CI + CG'I & 1351 \\ \hline
85 & F' + B'F' + DF' + B'DF' & 1351 \\ \hline
86 & K + C'K + DK + C'DK & 1351 \\ \hline
87 & L' + GL' + J'L' + GJ'L' & 1351 \\ \hline
88 & A'H'K & 1350 \\ \hline
89 & AD' + AD'F' & 1350 \\ \hline
90 & A'H + A'E'H & 1350 \\ \hline
91 & A'K + A'FK & 1350 \\ \hline
92 & D'E + D'EF' & 1350 \\ \hline
93 & D'J + A'D'J & 1350 \\ \hline
94 & EG' + A'EG' & 1350 \\ \hline
95 & FG' + D'FG' & 1350 \\ \hline
96 & FL' + DFL' & 1350 \\ \hline
97 & KL' + KL'P & 1350 \\ \hline
98 & A + AE' + AF' + AE'F' & 1350 \\ \hline
99 & A + AF + AJ' + AFJ' & 1350 \\ \hline
100 & A + AF' + AJ' + AF'J' & 1350 \\ \hline
\end{longtable}
}

\bibliography{sample}

\end{document}